%% file: A-FD_main.tex
\documentclass[11pt,a4paper]{article}

\usepackage{titlesec}
\usepackage{authblk}

\usepackage[utf8]{inputenc}
\usepackage[english]{babel}
\usepackage[T1]{fontenc} 
\usepackage{lmodern} 
\usepackage{microtype} 
\usepackage{csquotes}
\usepackage{enumitem}

\usepackage{graphicx}
\usepackage{caption}
\usepackage{subcaption}
\usepackage{amsmath}
\usepackage{amsthm}
\usepackage{bm}
\usepackage[overload]{empheq}
\usepackage{amsfonts}

\usepackage{multirow}
\usepackage{booktabs}
\usepackage{makecell}
\usepackage{threeparttable}

\usepackage{algorithm}
\usepackage{algpseudocode}

\usepackage[colorlinks=true,linkcolor=black,anchorcolor=black,citecolor=black,filecolor=black,menucolor=black,runcolor=black,urlcolor=black]{hyperref} 

\usepackage{xcolor}
\usepackage{tikz}
\usepackage{tikz-3dplot}
\usetikzlibrary{arrows.meta, patterns}

\usepackage{geometry}
\graphicspath{{img_paper/}}

\usepackage{mathtools}
\usepackage{cleveref}
\usepackage{acro}

\newtheorem{theorem}{Theorem}
\newtheorem{proposition}{Proposition}[section]

\newtheorem{remark}{Remark}

\numberwithin{equation}{section}

\newcounter{ass}
\Crefname{ass}{Assumption}{Assumptions}

\newcounter{cond}
\Crefname{cond}{Condition}{Conditions}

\newcounter{condBis}

\Crefname{condBis}{Condition}{Conditions}

\newtheorem{assumption}{Assumption}
\Crefname{assumption}{Assumption}{Assumptions}

\newtheorem{problem}{Problem}
\Crefname{problem}{Problem}{Problems}

\newtheorem{lemma}{Lemma}[section]
\Crefname{lemma}{Lemma}{Lemmas}

\Crefname{figure}{Figure}{Figures}
\Crefname{equation}{equation}{equations}

\newcommand{\pdev}[2]{\dfrac{\partial#1}{\partial#2}}
\newcommand{\TrNorm}[2]{\| #1 \|_{\frac{1}{2},#2}}
\newcommand{\mTrNorm}[2]{\| #1 \|_{-\frac{1}{2},#2}}
\newcommand{\Trspa}[1]{ H^{\frac{1}{2}}(#1) }
\newcommand{\mTrspa}[1]{ H^{-\frac{1}{2}}(#1) }
\newcommand{\bb}[1]{ b_{#1} }
\newcommand{\bh}[1]{ b_{#1,h} }
\newcommand{\GspPb}{generalized saddle-point problem}
\newcommand{\TriaOmega}{\mathcal{T}^{\Omega}_{h}}
\newcommand{\TriaOmegaDue}{\mathcal{T}^{\Omega_2}_{h_2}}
\newcommand{\TriaGamma}{\mathcal{T}^{\Gamma}_{h_2}}
\newcommand{\Khh}[1]{ \Tilde{K}_h^{#1} }
\newcommand{\Kh}[1]{ K_h^{#1} }
\newcommand{\Tbh}[1]{ \Tilde{b}_{#1,h} }
\newcommand{\Tb}[1]{ \Tilde{b}_{#1} }

\acsetup{pages/display = all}
\DeclareAcronym{IBM}{
  short = IBM ,
  long = immersed boundary method ,
  short-plural = s
}
\DeclareAcronym{FD}{
  short = FD method,
  long = fictitious domain method ,
  short-plural = s
}
\DeclareAcronym{FEM}{
  short = FEM ,
  long = finite element method ,
  short-plural = s
}
\DeclareAcronym{xFEM}{
  short = x-FEM ,
  long = extended finite element method ,
  short-plural = s
}
\DeclareAcronym{RIIS}{
  short = RIIS ,
  long = resistive immersed implicit surface ,
  short-plural = s
}
\DeclareAcronym{SBM}{
  short = SBM,
  long = shifted boundary method,
  short-plural = s
}
\DeclareAcronym{PDE}{
  short = PDE,
  long = partial differential equation,
  short-plural = s
}
\DeclareAcronym{A-BLM/FD}{
  short = A-BLM/FD,
  long = augmented \ac{BLM/FD}
}
\DeclareAcronym{BLM/FD}{
  short = BLM/FD,
  long = boundary Lagrange multiplier \ac{FD}
}
\DeclareAcronym{DLM/FD}{
  short = DLM/FD,
  long = distributed Lagrange multiplier \ac{FD}
}
\DeclareAcronym{CFD}{
  short = CFD,
  long = computational fluid dynamics
}

\title{Improving the accuracy of the fictitious domain method in domains with embedded inclusions}

\author[1]{Gregorio Casella}
\author[1]{Francesco Regazzoni}
\affil[1]{\footnotesize MOX Laboratory, Department of Mathematics, Politecnico di Milano, Italy}
\affil[ ]{\footnotesize \texttt{ \href{mailto:gregorio.casella@polimi.it}{gregorio.casella@polimi.it}, \href{mailto:francesco.regazzoni@polimi.it}{francesco.regazzoni@polimi.it} }}

\date{}

\begin{document}
\maketitle

\abstract{
\input{chapters_A_FD/abstract}

}

\input{chapters_A_FD/intro}

\input{chapters_A_FD/pb_setting}

\input{chapters_A_FD/aug_FD}

\input{chapters_A_FD/fem_discretization}

\input{chapters_A_FD/inexact_int}

\input{chapters_A_FD/results}

\input{chapters_A_FD/conclusion}

\section*{Acknowledgments}
The authors of this work are members of GNCS, ``Gruppo Nazionale per il Calcolo Scientifico'' (National Group for Scientific Computing) of INdAM (Istituto Nazionale di Alta Matematica).

\section*{Funding}
The authors acknowledge support from the project FIS, MUR, Italy 2025-2028, Project code: FIS-2023-02228, CUP: D53C24005440001, ``SYNERGIZE: Synergizing Numerical Methods and Machine Learning for a new generation of computational models''.
The simulations discussed in this work were, in part, performed on the HPC Cluster of the Department of Mathematics of Politecnico di Milano which was funded by MUR grant Dipartimento di Eccellenza 2023-2027.

\bibliographystyle{plain}
\bibliography{bibliography}

\end{document}

%% file: chapters_A_FD/abstract.tex
We introduce a novel unfitted finite element method for elliptic problems posed on domains with embedded inclusions.
Building upon the augmented boundary Lagrange multiplier fictitious domain (A-BLM/FD) approach originally developed for interface problems, the proposed approach extends the standard fictitious domain framework by enforcing a more regular extension of the solution inside the fictitious region.
This property allows the method to attain optimal convergence rates in settings where classical fictitious domain formulations usually exhibit reduced accuracy.
The method is simple to implement, does not require any enrichment of the finite element space, and provides an improved trade-off between computational cost and accuracy.
We analyze the method within the framework of generalized saddle-point problems, establishing the well-posedness of both the continuous and discrete formulations.
Two different inexact integration strategies are presented for the coupling terms, and analytical estimates for the resulting quadrature errors are derived. Although these strategies introduce additional quadrature errors, the corresponding estimates show that, for continuous piecewise linear finite elements, the global convergence of the method is not affected by the inexact integration. These theoretical findings are supported by numerical experiments in two and three dimensions, which confirm the predicted convergence behavior and demonstrate the improved accuracy of the proposed method compared with standard fictitious domain formulations.

%% file: chapters_A_FD/intro.tex
\section{Introduction}
\label{sec:intr}
Consider a domain containing an embedded inclusion, separated from the surrounding region by an interface, on which prescribed conditions are enforced, while a \ac{PDE} is posed in the surrounding domain.
This class of problems appears in a broad range of scientific and engineering applications, including \ac{CFD}, aerospace engineering, structural and civil engineering, and biomedicine. Typical examples include fluid flow around immersed solid bodies, heat or mass transfer in materials with embedded inclusions, and composite materials with heterogeneous internal structures.

In the context of the \ac{FEM}, classical approaches to this class of problems rely on \textit{body-fitted} (or \textit{conforming}) meshes that conform to the interface geometry, allowing the interface condition to be imposed directly on the mesh nodes. 
However, generating such meshes can be a challenging task, especially when interfaces evolve in time or have complex shapes.
For this reason, \textit{non-matching} methods such as the \ac{IBM} \cite{PESKIN1972252}, \ac{FD} \cite{BoffiGastaldi-FD/DLM}, \ac{SBM}  \cite{Scovazzi_SBM}, \ac{xFEM} \cite{X-FEM}, and level-set based formulations \cite{Level_set,FEdeleRIIS} have become popular. These approaches allow the use of an \textit{unfitted} (or \textit{non-conforming}) mesh defined on a simpler background domain containing the embedded inclusion.

In immersed methods such as \ac{IBM}, \ac{RIIS} method \cite{FEdeleRIIS} or \ac{FD}, the \ac{PDE} of the surrounding domain is extended to the whole background domain while the interface conditions are enforced in a weak sense. This is achieved through the use of Dirac delta functions (in the \ac{IBM} and \ac{RIIS} methods) or Lagrange multipliers (in the \ac{FD}) that can be either distributed (\acs{DLM/FD}) or boundary (\acs{BLM/FD}).
These methods extend the solution into the fictitious region in different ways, but generally do not enforce continuity of its normal derivative across the interface. As a result, the extended solution may exhibit jumps in its gradient across the interface, potentially reducing convergence rates on unfitted meshes \cite{convergence_IBM}.

A similar limitation arises in a different but related setting, namely elliptic interface problems, where two elliptic PDEs are posed in different subdomains and coupled through conditions at their common interface. In this context, an augmented version of the \ac{BLM/FD} method, termed \ac{A-BLM/FD}, was developed in \cite{regaz} to overcome the loss of accuracy associated with the limited regularity of the solution extension. The key idea is to construct a more regular extension of the solution inside the fictitious domain. Building upon the same underlying principle, in this work we develop a new augmented \ac{BLM/FD} formulation for elliptic problems posed on domains with embedded inclusions, where the \ac{PDE} is defined in the surrounding region and Dirichlet conditions are prescribed on the inclusion boundary.
We focus on the Poisson equation as a representative model for elliptic \acp{PDE}.
\Cref{sec:Pb_setting} introduces the model problem and presents its \ac{DLM/FD} (\Cref{sec:DLM/FD}), \ac{BLM/FD} (\Cref{sec:BLM/FD}) and \ac{RIIS} (\Cref{sec:RIIS}) formulations.
\Cref{sec:A-BLM/FD} introduces the \ac{A-BLM/FD} formulation and establishes its equivalence to the original problem, together with the existence and uniqueness of the physical solution.
In \Cref{sec:FEM_discr}, we conduct the analysis for the derived \ac{FEM} formulation.
\Cref{sec:inexact_int} investigates how inexact integration of the coupling terms affects the solvability and convergence of the discrete method.
Finally, in \Cref{sec:num_res}, we conduct some numerical tests on both two- and three-dimensional benchmark problems.

\subsection{Notation}
\label{sec:notation}
Let us consider a bounded Lipschitz domain $D\subset \mathbb{R}^d$ where $d=2,3$.
We denote by $H^m(D)$ the standard Sobolev space \cite[Sec 7.7]{salsa} for an integer $m\geq 0$, endowed with the classical scalar product $(\cdot,\cdot)_{m,D}$, norm $\| \cdot \|_{m,D}$ and seminorm $|\cdot|_{m,D}$.
For the particular case $m=0$, we retrieve the space of square integrable functions on $D$ denoted also as $L^2(D)$.
For $m\geq 1$, we  denote by $H^m_{\Gamma^*}(D)$ the subset of $H^m(D)$ whose elements have zero trace on $\Gamma^* \subseteq \partial D$.
Moreover, we denote the traces' space by $\Trspa{\partial D}$ endowed with the norm
\[
\TrNorm{\mu}{\partial D} = \inf \left\{ 
\| u\|_{1,D} \quad \mathrm{ s.t. } \quad u\in H^1(D) , \: u|_{\partial D} = \mu
\right\}.
\]
We denote by $\mTrspa{\partial D}$ the dual space of $\Trspa{\partial D}$ and with $\langle \cdot , \cdot \rangle_{\partial D} $ the duality pairing between these spaces.
For the particular case in which $\partial D$ is the interface $\Gamma$, the subscript in the duality pairing will be omitted.
Finally, given a generic Banach space $V$, we denote by $V^*$ its dual and by $\prescript{}{*}{\langle} \cdot, \cdot \rangle$ the duality pairing between these spaces.

%% file: chapters_A_FD/pb_setting.tex
\section{Problem setting}
\label{sec:Pb_setting}
\begin{figure}
    \centering
    \includegraphics[width=0.4\linewidth]{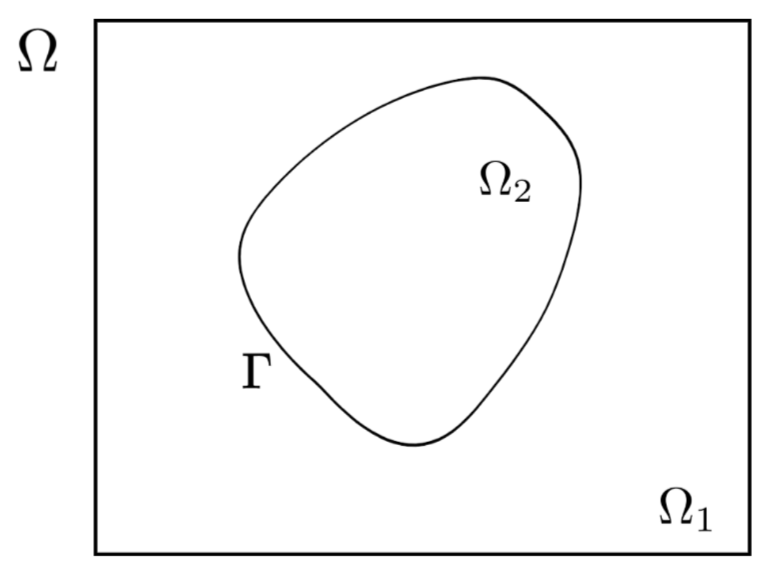}
    \caption{Geometric configuration of the domains in the two-dimensional case.}
    \label{fig:domains}
\end{figure}

Let $\Omega \subset \mathbb{R}^d$ ($d=2,3$) be a bounded domain, partitioned into two non-overlapping Lipschitz subdomains $\Omega_1$ and
$\Omega_2$, i.e.  $ \Omega_1 \cap \Omega_2 = \emptyset $. 
We consider the subdomain $\Omega_2$ to be immersed into $\Omega$, so that the interface $\Gamma$ between the two subdomains is simply given by $\partial \Omega_2$ (\Cref{fig:domains}).
Finally, let us consider a partition of the external boundary $\partial \Omega$ into non-overlapping (possibly empty) subsets $\Gamma_D$ and $\Gamma_N$.

Given some forcing term $f:\Omega\to\mathbb{R}$ and interface datum $g:\Gamma\to\mathbb{R}$, we consider the following Poisson problem:
\begin{equation}
\label{eq:strong}
    \begin{cases}
        - \Delta u_1 = f & \mathrm{in} \; \Omega_1 ,\\
        u_1 = 0 & \mathrm{on} \; \Gamma_D ,\\
        \pdev{u_1}{\textbf{n}} = 0 & \mathrm{on} \; \Gamma_N ,\\
        u_1 = g & \mathrm{on} \;\Gamma ,\\
    \end{cases}
\end{equation}
where $\textbf{n}$ is the outward unit normal vector to $\partial \Omega$. \\
It is well known that the weak formulation of the latter problem reads as follows.
\begin{problem}
\label{pb:weak}
Find $ u_1 \in V_1 = H_{\Gamma_D}^{1}(\Omega_1)$ s.t.
$u_1 = g$ on $\Gamma$ in the sense of traces, and
\begin{equation*}
    \left(\nabla u_1 , \nabla v_1\right)_{0,\Omega_1} = \left(f , v_1 \right)_{0,\Omega_1}  \forall \, \, v_1 \in H^{1}_{\Gamma_D \cup \Gamma}(\Omega_1).
\end{equation*}
\end{problem}
The well-posedness of \Cref{pb:weak} is a classical result in literature \cite[Ch. 3]{quarteroni2020numerical} and can be easily proved by applying the Lax--Milgram theorem \cite[Lemma 3.1]{quarteroni2020numerical}.\\

In the spirit of the immersed approaches, we will now introduce alternative formulations of \Cref{pb:weak} based on the idea of seeking a global solution $u \in H_{\Gamma_D}^{1}(\Omega) $ which satisfies in some weak sense the Dirichlet condition on the interface $\Gamma$.
Then the solution of \Cref{pb:weak} can be retrieved as $u_1 = u|_{\Omega_1}$.

\subsection{\ac{DLM/FD} formulation}
\label{sec:DLM/FD}
As is customary in fictitious domain approaches, we extend the equation to the entire domain $\Omega$. We then modify the equation with additional terms whose aim is to weakly impose the Dirichlet condition at the interface. In \ac{DLM/FD} \cite{BoffiGastaldi-FD/DLM} this is done through the use of a distributed Lagrange multiplier defined over the immersed domain. The distributed Lagrange multiplier acts directly on the fictitious solution, enforcing an extended version of the Dirichlet condition over the whole domain $\Omega_2$.
We define the distributed Lagrange multiplier $\lambda_d $ on $H^{1}(\Omega_2)^*$, dual space of $H^{1}(\Omega_2)$, endowed with the duality pairing $\langle \cdot ,\cdot \rangle_{\Omega_2}$. For this formulation, with a slight abuse of notation, we extend $g$ to the whole $\Omega_2$, keeping the same notation.

\begin{problem}
\label{pb:DLM}
Find $ u \in V = H_{\Gamma_D}^{1}(\Omega)$  and $\lambda_d \in H^{1}(\Omega_2)^*$ such that
\begin{equation*}
    \begin{cases}
    \left(\nabla u , \nabla v \right)_{0,\Omega} + \langle \lambda_d, v \rangle_{\Omega_2} = \left(f , v \right)_{0,\Omega} & \forall \, \, v \in V ,\\
    \langle \mu_d, u-g \rangle_{\Omega_2} = 0 & \forall \, \, \mu_d \in H^{1}(\Omega_2)^* .
    \end{cases}
\end{equation*}
\end{problem}

\subsection{\ac{BLM/FD} formulation}
\label{sec:BLM/FD}
In the context of fictitious domain approaches, another possibility is to adopt boundary Lagrange multipliers, instead of the distributed ones. This corresponds to imposing the Dirichlet condition only at the interface $\Gamma$, rather than extending it inside the immersed domain $\Omega_2$.
Therefore, in this case, we consider as additional unknown $\lambda \in Q = \mTrspa{\Gamma}$ defined only on the interface, and the corresponding formulation reads:
\begin{problem}
\label{pb:BLM}
Find $ u \in V $ and $\lambda \in Q$ such that
\begin{equation*}
    \begin{cases}
    \left(\nabla u , \nabla v \right)_{0,\Omega} + \langle \lambda, v \rangle = \left(f , v \right)_{0,\Omega} & \forall \, \, v \in V ,\\
    \langle \mu , u-g \rangle = 0 & \forall \, \, \mu \in Q.
    \end{cases}
\end{equation*}
\end{problem}

In the latter formulation, the boundary Lagrange multiplier admits a physical interpretation. Integrating by parts, $\lambda$ can be identified with the jump of the solution's gradient across the interface
\[
\lambda = \pdev{u|_{\Omega_1}}{\textbf{n}_2} - \pdev{u|_{\Omega_2}}{\textbf{n}_2} \quad \text{ on } \Gamma,
\]
where $\textbf{n}_i$ is the unit vector, normal to the interface, directed outward $\Omega_i$ for $i =1,2$.

\subsection{\ac{RIIS} formulation}
\label{sec:RIIS}
For both FD formulations, an additional unknown must be introduced in the system, defined either on the immersed domain or along the interface. Consequently, in both cases, it is necessary to construct an additional triangulation to overlap with the larger background computational domain.

In contrast, the RIIS method \cite{FEdeleRIIS} does not require additional Lagrange multipliers or independent meshes but just a function $\varphi:\Omega \rightarrow \mathbb{R}$ whose zero level set describes the interface, i.e. $\Gamma = \{x \in \Omega \mid \varphi(x) = 0 \}$. This function is assumed to be a signed distance function, namely to fulfill $|\nabla \varphi| = 1$ in a neighborhood of $\Gamma$.
The idea behind this approach is to augment the standard formulation with an additional resistive term, which, through a smoothed Dirac delta function $\delta_{\varepsilon}$, approximately enforces the Dirichlet condition in a narrow region surrounding the interface. Also for this formulation,
with a slight abuse of notation, we extend $g$ to a neighborhood of the interface, keeping the same notation.
\begin{problem}
\label{pb:RIIS}
Find $ u \in V $ such that
\begin{equation*}
    \left( \nabla u , \nabla v \right)_{0,\Omega} 
    + \left( \delta_{\varepsilon}(\varphi) \frac{R}{\varepsilon} \ (u - g) , v \right)_{0,\Omega}  =  \left( f, v \right)_{0,\Omega}  \hspace{1em} \forall \, \, v \in V,
\end{equation*}
where $R>0$ is the resistive parameter, $\varepsilon >0$ the smoothing factor   and 
\[
\delta_{\varepsilon}(\varphi) =
\begin{cases}
    (1 + \cos(\pi \varphi/\varepsilon))/(2\varepsilon) & \text{ if } |\varphi |\leq \varepsilon , \\
    0 & \text{ if } |\varphi |> \varepsilon . \\
\end{cases}
\]
\end{problem}
We remark that, unlike the \ac{BLM/FD} formulation, the \ac{RIIS} method imposes the interface condition approximately. Recovering the original problem requires a suitable limiting process involving both the resistive parameter and the smoothing width epsilon, which is typically chosen in relation to the mesh size.

%% file: chapters_A_FD/aug_FD.tex
\section{\ac{A-BLM/FD} formulation}
\label{sec:A-BLM/FD}
As previously noted, standard fictitious domain formulations extend the solution into the immersed region $\Omega_2$ without explicitly enforcing continuity of its normal derivative across the interface. Hence, with these formulations, the global solution $u$ typically belongs to $H^{1+s}(\Omega)$ for $0 \leq s < 1/2$, leading to a sub-optimal convergence of the $H^1$-error.

Therefore, aiming to recover at least linear convergence of the $H^1$-error, we construct an extension that also preserves the continuity of the normal derivative across the interface.
In conclusion we need to find the extension $u \in H^1(\Omega)$ such that \\
\[
\begin{cases}
    u= u_1 & \text{ on } \Gamma ,\\
    \pdev{u}{\textbf{n}_1} = \pdev{u_1}{\textbf{n}_1} & \text{ on } \Gamma.
\end{cases}
\]
It is easy to prove that the latter conditions are necessary and sufficient to guarantee $u \in H^2(\Omega)$, provided that $u|_{\Omega_i} \in H^2(\Omega_i)$ for $i=1,2$.
In \cite{regaz}, a similar issue arising in interface problems is addressed by introducing an additional unknown $z\in H^1(\Omega_2)$, which is the $H^1$ Riesz representative of the Lagrange multiplier $\lambda$ composed with the trace operator on the interface.
Building upon this principle, here we propose the following formulation for the problem considered in this work.

\begin{problem}
\label{pb:A-BLM/FD}
Find $ u \in V $, $\lambda \in Q = \mTrspa{\Gamma}$ and $z \in Z = H^1(\Omega_2)$ such that
\begin{equation*}
    \begin{cases}
    \left(\nabla u , \nabla v\right)_{0,\Omega} + \left( z,  v\right)_{0,\Omega_2}  = \left(f , v\right)_{0,\Omega}  & \forall \, \, v \in V , \\
    \left( z , s \right)_{1,\Omega_2}  = \langle \lambda , s \rangle & \forall \, \, s \in Z ,\\
    \langle \mu , u-g \rangle = 0 & \forall \, \, \mu \in Q .
    \end{cases} 
\end{equation*}
\end{problem}

\noindent
The following result addresses the equivalence of \Cref{pb:A-BLM/FD} and \Cref{pb:weak}.

\begin{theorem}
\label{th:equivalence_P1-P2}
Let $\Omega_1$ (and consequently $\Omega_2$) be a bounded $C^{k+3}$-domain for some $k \geq 0$.
Assume $f \in H^{k+1}(\Omega)$ and $g \in H^{k+\frac{5}{2}}(\Gamma)$.
Then, \Cref{pb:A-BLM/FD} admits a solution ($u$, $z$, $\lambda$), unique in terms of $u|_{\Omega_1}$.
Moreover, \Cref{pb:weak} and \Cref{pb:A-BLM/FD} are equivalent, with the identification $u_1 = u|_{\Omega_1}$.
Furthermore, $u \in H^2_{\Gamma_D}(\Omega) $, $z \in H^{k+1}(\Omega_2)$ and $\lambda \in H^{k - \frac{1}{2}}(\Gamma)$.
\end{theorem}

\begin{proof}
We first establish the existence of a solution to \Cref{pb:A-BLM/FD} by constructing one from the solution of \Cref{pb:weak}. We then prove the converse implication, which also guarantees the uniqueness of the restriction $u|_{\Omega_1}$.
By standard regularity results, the solution $u_1$ of \Cref{pb:weak} belongs to $H_{\Gamma_D}^{k+3}(\Omega_1)$ \cite[Th.~8.14]{salsa}.
We now consider the following bi-harmonic problem

\textit{Find} $u_2: \Omega_2 \to \mathbb{R}$ \textit{such that}
\begin{equation}
\label{p*}
\tag{P$^*$}
    \begin{cases}
    -\Delta^2 u_2 + \Delta u_2 = \Delta f - f & \text{in } \Omega_2 ,\\
    u_2 = u_1 = g & \text{on } \Gamma , \\
    \pdev{u_2}{\textbf{n}_2} = g_2 & \text{on } \Gamma ,\\
    \end{cases} 
\end{equation}
where $g_2 = -\pdev{u_1}{\textbf{n}_1} \in H^{k+\frac{3}{2}}(\Gamma)$.
The solution $u_2$ exists, is unique, and by regularity results, it belongs to $H^{k+3}(\Omega_2)$ \cite[Th.~1.11]{girault2012finite}.
Therefore, we can define
\[
u = 
\begin{cases}
u_1 & \text{in } \Omega_1, \\
u_2 & \text{in } \Omega_2, \\
\end{cases}
\]
and thanks to (\ref{p*})$_{II}$ and (\ref{p*})$_{III}$ we can conclude that $ u \in H_{\Gamma_D}^2(\Omega)$ \cite{regaz}. 
Then, we define $z = f + \Delta u_2 \in H^{k+1}(\Omega_2)$  and $\lambda = \frac{\partial z}{\partial \textbf{n}_2} \in H^{k-\frac{1}{2}}(\Gamma)$.
Now our aim is to prove that $(u , z , \lambda)$ is a solution of \Cref{pb:A-BLM/FD}.
By definition $ u = g$ on $\Gamma$, then (\ref{pb:A-BLM/FD})$_{III}$ is satisfied.
By exploiting the definition of $z$, we can rewrite (\ref{p*})$_{I}$ as
\[
-\Delta z + z = 0,
\]
whose weak formulation corresponds to (\ref{pb:A-BLM/FD})$_{II}$.

\noindent
By applying the Green formula to the definition of $z$, we have for any $v \in V$
\[
\left( \nabla u_2 , \nabla v\right)_{0,\Omega_2} - \langle \frac{\partial u_2}{\partial \textbf{n}_2} , v \rangle  + \left( z , v \right)_{0,\Omega_2} = \left( f , v \right)_{0,\Omega_2} .
\]
With the same strategy, from \cref{eq:strong} we obtain
\[
\left( \nabla u_1 , \nabla v\right)_{0,\Omega_1} - \langle \frac{\partial u_1}{\partial \textbf{n}_1} , v \rangle = \left( f , v \right)_{0,\Omega_1} .
\]
Summing up the latter two equations, exploiting the definition of $u$ and (\ref{p*})$_{III}$, we obtain (\ref{pb:A-BLM/FD})$_{I}$.

Conversely, we now proceed to demonstrate that, by restricting the solution of \Cref{pb:A-BLM/FD}, we obtain the solution of \Cref{pb:weak}.
Let $u \in H_{\Gamma_D}^{1}(\Omega), \, z \in H^{1}(\Omega_2)$ and $ \lambda \in \mTrspa{\Gamma}$ be solutions of \Cref{pb:A-BLM/FD}.
Defining $u_1 = u|_{\Omega_1}$, (\ref{pb:A-BLM/FD})$_{III}$ guarantees that the Dirichlet condition $u_1 = g$ is satisfied on the interface $\Gamma$.
By taking a test function $v_1 \in V$ such that vanishes in $\Omega_2$, (\ref{pb:A-BLM/FD})$_{I}$ entails
\begin{align*}
    &\left( \nabla u_1 , \nabla v_1 \right)_{0,\Omega_1} = \left( f , v_1 \right)_{0,\Omega_1} ,
\end{align*}
obtaining \Cref{pb:weak}.\\
\end{proof}

For reasons that will become clearer in what follows, we now recast \Cref{pb:A-BLM/FD} as a \GspPb{} \cite{GenSaddlePointPb}.
To this end, we explicitly define $z$ as the $H^1$ Riesz representative of $\lambda$ composed with the trace operator on the interface.
Hence, we define the operator $\psi: Q \to Z$ such that given $\mu \in Q$
\begin{equation}
\label{eq:def_psi}
(\psi(\mu) , s)_{1,\Omega_2} = \langle \mu , s \rangle \quad \forall \, \, s \in Z .
\end{equation}
The operator $\psi$ is well-defined, linear, continuous and injective. 
Moreover, we notice that, if $(u,z,\lambda)$ is a solution of \Cref{pb:A-BLM/FD}, then $z = \psi(\lambda)$.
Therefore, we can reformulate \Cref{pb:A-BLM/FD} by exploiting the latter dependence and by replacing $z$ with $\psi(\lambda)$.

\begin{problem}
\label{pb:cont_SPpb}
Find $u \in V$ and $\lambda \in Q$ such that
\begin{equation*}
    \begin{cases}
    a\left( u , v \right) + \bb{1}\left( v, \lambda \right)= \left( f , v \right)_{0,\Omega} & \forall \, \, v \in V ,\\
    \bb{2}\left( u, \mu \right) = \langle \mu , g\rangle & \forall \, \, \mu \in Q ,\\
    \end{cases}
\end{equation*}
\end{problem}
\noindent
where
\begin{align*}
a\left( u , v \right) &= \left( \nabla u , \nabla v \right)_{0,\Omega} & \forall \, \, u,v \in V ,\\
\bb{1}\left( u,\lambda  \right) &= \left( \psi(\lambda) , u \right)_{0,\Omega_2}  & \forall \, \, (u,\lambda) \in V \times Q ,\\
\bb{2}\left( u, \lambda \right) &= \langle \lambda , u \rangle  & \forall \, \, (u,\lambda) \in V \times Q .\\
\end{align*}

%% file: chapters_A_FD/fem_discretization.tex
\section{\ac{FEM} discretization}
\label{sec:FEM_discr}
Let $\TriaOmega$ and $\TriaOmegaDue$ be families of regular and \textit{quasi-uniform} meshes in $\Omega$ and $\Omega_2$ respectively.
The triangulation associated with the interface $\Gamma$ is defined as the collection of the exterior edges ($d=2$) or faces ($d=3$) of $\TriaOmegaDue$, and it is denoted by $\TriaGamma$.
Therefore, we denote by $h$ the mesh size of $\TriaOmega$ and by $h_2$ the mesh size of both $\TriaOmegaDue$ and $\TriaGamma$. 
Let $V_h \subset V$, $Z_h \subset Z$ and $Q_h \subset Q$ be conforming finite element spaces constructed on the meshes $\TriaOmega$, $\TriaOmegaDue$, and $\TriaGamma$ respectively.
For the sake of clarity, in what follows, we will use the notation $ \| \cdot \|_V = \| \cdot \|_{1,\Omega} $, $ \| \cdot \|_Z = \| \cdot \|_{1,\Omega_2} $, and $ \| \cdot \|_Q = \mTrNorm{\cdot}{\Gamma}$. 
Then, the finite element approximation of \Cref{pb:A-BLM/FD} reads:
\begin{problem}
\label{pb:A-BLM/FD_discr}
Find $u_h \in V_h$, $z_h \in Z_h$ and $\lambda_h \in Q_h$ such that
\begin{equation*}
    \begin{cases}
    \left( \nabla u_h , \nabla v_h\right)_{0,\Omega}  + \left( z_h , v_h \right)_{0,\Omega_2} = \left( f , v_h \right)_{0,\Omega} & \forall \, \, v_h \in V_h , \\
    \left( z_h , s_h \right)_{1,\Omega_2} = \langle \lambda_h, s_h \rangle & \forall \, \, s_h \in Z_h, \\
    \langle \mu_h,u_h  \rangle = \langle \mu_h ,g \rangle & \forall \, \, \mu_h \in Q_h .\\
    \end{cases}
\end{equation*}
\end{problem}
To study the well-posedness of \Cref{pb:A-BLM/FD_discr}, we rely on the theory of \GspPb{s}.
Let us first define the discrete counterpart of the operator $\psi$.
Let $\psi_h: Q_h \to Z_h$ such that, given $\mu_h \in Q_h$
\begin{equation}
\label{eq:def_psih}
(\psi_h(\mu_h) , s_h)_{1,\Omega_2} = \langle \mu_h , s_h \rangle \quad \forall \, \, s_h \in Z_h. 
\end{equation}
This allows us to recast \Cref{pb:A-BLM/FD_discr} in the framework of \GspPb{s}, obtaining the finite element approximation of \Cref{pb:cont_SPpb}.
\begin{problem}
Find $u_h \in V_h$ and $\lambda_h \in Q_h$ such that
\label{pb:discr_SPpb}
\begin{equation*}
    \begin{cases}
    a\left( u_h , v_h\right) + \bh{1}\left( v_h ,\lambda_h \right)= \left( f , v_h \right)_{0,\Omega} & \forall \, \, v_h \in V_h, \\
    \bb{2}\left( u_h , \mu_h\right) = \langle \mu_h, g \rangle & \forall \, \, \mu_h \in Q_h ,\\
    \end{cases}
\end{equation*}
\end{problem}
\noindent
where
\[
\bh{1}(u_h , \lambda_h) = \left( \psi_h (\lambda_h) , u_h\right)_{0,\Omega_2} \quad \forall \, \,(u_h , \lambda_h) \in V_h \times Q_h.
\]
Before proving the well-posedness of \Cref{pb:discr_SPpb}, we need to introduce some additional assumptions.
\begin{assumption}
\label{ass:exact}
Given the finite element spaces $V_h, Z_h$ and $Q_h$, we assume that
\renewcommand{\labelenumi}{A\ref{ass:exact}.\arabic{ass}}
\renewcommand{\theass}{(A\ref{ass:exact}.\arabic{ass})}
\begin{enumerate}[align=left]
    \usecounter{ass}
    \item \label{ass:kernel1}
    \[
    \forall \, \mu_h \in Q_h \backslash \{0\} \quad \exists \, s_h \in Z_h :  \quad \langle \mu_h , s_h \rangle > 0 ,
    \]
    \item \label{ass:best_approx}
    \[
    \forall \, v \in V \quad \exists \, v_h \in V_h : \quad \| v - v_h \|_{0,\Omega} \leq C h | v |_{1,\Omega} ,
    \]
    \item \label{ass:inv_ineq}
    \[
    \exists \, C_I>0 : \quad | s_h |_{1,\Omega_2} \leq C_I h_{2}^{-1} \|s_h \|_{0,\Omega_2} \quad \forall \, s_h \in Z_h.
    \]
\end{enumerate}
\end{assumption}

\noindent
\Cref{ass:kernel1} is a kernel condition for the duality pairing $\langle \cdot,\cdot \rangle $ which is fulfilled e.g. if the space $Q_h$ is selected as the trace space of $Z_h$.
\Cref{ass:best_approx} is a standard result if, for example, we choose $V_h$ as a piecewise linear finite element space \cite{quarteroni2020numerical}.
\Cref{ass:inv_ineq} instead is the classical inverse inequality, which holds under the assumption of regularity and quasi-uniformity of $\TriaOmegaDue$ \cite{quarteroni2020numerical}.

\begin{lemma}
\label{lm:kernel2}
Let $V_h$ and $Z_h$ be finite element spaces, whose mesh sizes are $h$ and $h_2$, respectively.
If we assume that \ref{ass:best_approx} and \ref{ass:inv_ineq} hold, then for sufficiently small $h/h_2$ the following kernel inequality holds
    \[
    \forall \, s_h \in Z_h \backslash \{0\} \quad \exists \, v_h \in V_h :  \quad \left( s_h , v_h \right)_{0,\Omega_2} > 0.
    \]
\end{lemma}

\begin{proof}
It can be proved that there exists a continuous extension operator $\mathcal{E}: H^1(\Omega_2) \to H_{\Gamma_D}^1(\Omega)$ such that 
$\mathcal{E}(s)\Big|_{\Omega_2} = s$ and 
\[
 \| \mathcal{E}(s) \|_{1,\Omega} \leq C' \| s \|_{1,\Omega_2} .
\]
for some $C'>0$.
Then, given $s_h \in Z_h \backslash \{0\}$, we define $v = \mathcal{E}(s_h) $.
Since $v$ belongs to $H_{\Gamma_D}^1(\Omega)$, we can approximate it by its best approximation $v_h \in V_h$, and exploiting \ref{ass:best_approx} we have
\begin{align*}
    \left( s_h , v_h \right)_{0,\Omega_2} &= \left( s_h , v \right)_{0,\Omega_2} + \left( s_h , v_h - v \right)_{0,\Omega_2} = \|s_h \|_{0,\Omega_2}^2 + \left( s_h , v_h - v\right)_{0,\Omega_2} \\
    &\geq \|s_h \|_{0,\Omega_2}^2 - \|s_h \|_{0,\Omega_2} \: \|v_h - v \|_{0,\Omega_2} 
    = \|s_h \|_{0,\Omega_2} \left(\|s_h \|_{0,\Omega_2} - \|v_h - v \|_{0,\Omega} \right) \\
    &\geq \|s_h \|_{0,\Omega_2} \left( \|s_h \|_{0,\Omega_2} - C h | v |_{1,\Omega} \right)
    \geq \|s_h \|_{0,\Omega_2} \left( \|s_h \|_{0,\Omega_2} - C h \| v \|_{1,\Omega} \right) \\
    &\geq \|s_h \|_{0,\Omega_2} \left( \|s_h \|_{0,\Omega_2} - C'' h \| s_h \|_{1,\Omega_2} \right).
\end{align*}
By exploiting \ref{ass:inv_ineq}, we conclude the proof as follows
\begin{align*}
    \left( s_h , v_h \right)_{0,\Omega_2} \geq \|s_h \|_{0,\Omega_2} \left( \|s_h \|_{0,\Omega_2} - C'' h  \sqrt{1+C_I^2 h_2^{-2}}  \| s_h \|_{0,\Omega_2}\right) = 
    \|s_h \|_{0,\Omega_2}^2 \left( 1 - C'' \frac{h}{h_{2}} \sqrt{ h_2^{2} +C_I^2} \right).
\end{align*}
Therefore, for sufficiently small $ h/ h_{2}$ the statement of this Lemma holds.\\
\end{proof}

From the theory of \GspPb \, \cite{GenSaddlePointPb}, the solution $u_h$ of \Cref{pb:discr_SPpb} exists if the following conditions are satisfied:
\renewcommand{\labelenumi}{(\Roman{cond})}
\renewcommand{\thecond}{(\Roman{cond})}
\begin{enumerate}[align=left]
  \usecounter{cond}
    \item\label{itm:1} $\exists \, \alpha > 0: \quad \forall \, u_h \in \Kh{2} \quad \sup\limits_{v_h \in \Kh{1}} \dfrac{a(u_h,v_h)}{\|v_h \|_V} \geq \alpha \|u_h\|_V$ ,\\
    \item\label{itm:2} $\forall \, v_h \in \Kh{1} \backslash \{0\} \quad \sup\limits_{u_h \in \Kh{2}}  a(u_h,v_h) > 0 $ , \\
    \item\label{itm:3} $\exists \, \beta_{1,h} > 0: \quad  \forall \, \mu_h \in Q_h \quad \sup\limits_{v_h \in V_h} \dfrac{\bh{1}(v_h,\mu_h)}{\|v_h \|_V  } \geq \beta_{1,h} \|\mu_h \|_Q $ ,\\
    \item\label{itm:4} $\exists \, \beta_2 > 0: \quad  \forall \, \mu_h \in Q_h \quad \sup\limits_{v_h \in V_h} \dfrac{\bb{2}(v_h,\mu_h)}{\|v_h \|_V  } \geq \beta_2 \|\mu_h \|_Q$,
\end{enumerate}
where $\Kh{i}$ are the kernel of the bilinear forms $\bh{1}(\cdot,\cdot)$ and $\bb{2}(\cdot,\cdot)$, defined as follows
\begin{align*}
    \Kh{1} &= \left\{ v_h \in V_h :\quad \bh{1}(v_h,\mu_h) = \left( \psi_h(\mu_h),v_h \right)_{0,\Omega_2} = 0 \quad \forall \, \mu_h \in Q_h  \right\} ,\\
    \Kh{2} &= \left\{ v_h \in V_h :\quad \bb{2}(v_h,\mu_h) = \langle \mu_h,v_h \rangle = 0 \quad \forall \, \mu_h \in Q_h  \right\}.
\end{align*}

\noindent
At this stage of the analysis, \cref{itm:1} will be assumed as an assumption.
\begin{assumption}
\label{ass:cond1_exact}
    We assume that the inf-sup condition for $a(\cdot,\cdot)$, i.e. \cref{itm:1}, holds for some positive constant $\alpha$ independent of $h$.
\end{assumption}

\noindent
\Cref{itm:3} allows the constant $\beta_{1,h}$ to depend on the mesh size $h$. This entails that the stability and convergence estimates are not guaranteed as $h\to 0$ for the Lagrange multiplier $\lambda_h$.
However, $\lambda_h$ is just an auxiliary variable in our formulation, and the mesh dependence of $\beta_{1,h}$ does not prevent us from establishing mesh-independent stability and convergence estimates for the primary variable $u_h$, as shown in \Cref{th:conv_exact}.
\Cref{itm:4} corresponds to requiring that the pair $V_h$-$Q_h$ be \textit{inf-sup} stable, in the sense of the Ladyzhenskaya--Babu\v{s}ka--Brezzi (LBB) condition \cite{Mixed_FEM_Boffi}. In this particular case, this is guaranteed whenever $h \leq C h_2$ for some constant $C > 0$.

\begin{theorem}
\label{th:ExUn_exact}
    Suppose that the same regularity hypothesis of \Cref{th:equivalence_P1-P2} holds.
    Moreover, assume that \Cref{ass:exact,ass:cond1_exact} are satisfied and that $h/h_2$ is small enough to guarantee both the result of \Cref{lm:kernel2} and the \textit{inf-sup} stability of the pair $V_h$-$Q_h$.
    Then, \Cref{pb:A-BLM/FD_discr} has a unique solution $\left(u_h ,z_h, \lambda_h \right) \in V_h \times Z_h \times Q_h$.
\end{theorem}

\begin{proof}
To prove this theorem, we must show that \crefrange{itm:2}{itm:4} are satisfied, since \cref{itm:1} already holds thanks to \Cref{ass:cond1_exact}.
As previously noted, \cref{itm:4} is equivalent to requiring the \textit{inf-sup} stability of the pair $V_h$-$Q_h$, which is already assumed in the hypothesis.
For what concerns \cref{itm:3}, we define the operator $S_h : Q_h \to (Z_h)^*$ such that given $\mu_h \in Q_h$
\[
\prescript{}{*}{\langle S_h(\mu_h), s_h \rangle} =
\langle \mu_h , s_h \rangle \quad \forall \, s_h \in Z_h.
\]
The operator $S_h$ allows us to pass from the duality between $(Z_h)^* $-$ Z_h$ to the duality between $\mTrspa{\Gamma} $-$\Trspa{\Gamma}$.
Thanks to assumption \ref{ass:kernel1}, it can be shown that the operator $S_h$ is injective, and since $Q_h$ is finite-dimensional, the inverse of $S_h$ is well-defined on its image and it is bounded. Therefore, the following $h$-dependent bound can be obtained. Given $\mu_h \in Q_h$
\begin{align*}
\|\mu_h \|_Q &\leq C_h \|S_h(\mu_h) \|_{Z_h^*} = C_h \sup\limits_{s_h \in Z_h} \dfrac{\langle \mu_h,s_h \rangle}{\|s_h \|_Z } \\
&\leq C_h \sup\limits_{s_h \in Z_h} \dfrac{\left( \psi_h(\mu_h),s_h \right)_{1,\Omega_2}}{\|s_h \|_Z } = C_h \|\psi_h(\mu_h) \|_Z.
\end{align*}
We now consider the operator $H_h : Z_h \to (V_h)^*$ such that given $s_h \in Z_h$
\[ 
\prescript{}{*}{\langle H_h(s_h), v_h \rangle} = \left( s_h , v_h \right)_{0,\Omega_2} \quad \forall \, v_h \in V_h.
\]
Thanks to \Cref{lm:kernel2}, the operator $H_h$ is injective, and using arguments similar to those employed for the operator $S_h$, we can further develop the latter $h$-dependent bound, thus proving \cref{itm:3}
\begin{align*}
\|\mu_h \|_Q \leq  C_h \|\psi_h(\mu_h) \|_Z \leq \Tilde{C}_h \| H_h\left(\psi_h(\mu_h)\right)\|_{V_h^*} = \Tilde{C}_h \sup\limits_{v_h \in V_h} \dfrac{\left( \psi_h(\mu_h),v_h \right)_{0,\Omega_2}}{\|v_h \|_V }.
\end{align*}

We conclude the proof by discussing \cref{itm:2}.
\Cref{itm:3,itm:4} imply that $\operatorname{Kern}\left( (\bh{1})^\top\right)= \operatorname{Kern}\left( (\bb{2})^\top\right) = \{0\} $,
meaning that $\Kh{1}$ and $\Kh{2}$ have the same dimensions \cite[Prop 3.1.2]{Mixed_FEM_Boffi}. 
Since we are dealing with finite-dimensional spaces and \cref{itm:1} holds, \cref{itm:2} is implied \cite[eq. 2.21]{GenSaddlePointPb}. \\
\end{proof}

\begin{theorem}
\label{th:conv_exact}
    Under the hypotheses of \Cref{th:ExUn_exact},
    if $\left(u ,z,\lambda \right)$ is the solution to \Cref{pb:A-BLM/FD}, then, for some $\Tilde{C}>0$ independent of $h$, the following convergence estimate holds
\begin{align*}
    \|u - u_h\|_V \leq \Tilde{C} & \left[ \inf\limits_{v_h \in V_h} \|u -v_h \|_V + \inf\limits_{\mu_h \in Q_h} \|\lambda - \mu_h \|_Q + \inf \limits_{s_h \in Z_h} \| z-s_h\|_Z 
    \right].
\end{align*}
\end{theorem}
\begin{proof}
For a generic \GspPb{}, the following convergence estimate holds \cite[Th.2.2]{GenSaddlePointPb}
\begin{align*}
    \|u-u_h \|_V 
    \leq C(1+\alpha^{-1}) \Big\{ &(1 + \gamma) \left[\inf_{v_h \in \Kh{2}} \|u-v_h \|_V + \inf_{v_h \in V_h} \|u-v_h \|_V \right] \\
    & + \inf_{\mu_h \in Q_h} \left[ \| \lambda - \mu_h \|_Q + \sup_{v_h \in V_h} \dfrac{(\bb{1} - \bh{1})(v_h,\mu_h)}{\|v_h \|_V} \right] \Big\} ,
\end{align*}
where  $C>0$ is independent of $h$ and $\gamma$ is the continuity constant for the bilinear form $a(\cdot,\cdot)$. Moreover, for some $C'>0$ independent of $h$
\begin{align*}
    \inf_{v_h \in \Kh{2}} \|u-v_h \|_V &\leq C' (1 + (\beta_2)^{-1}) \left\{ \inf_{v_h \in V_h} \left[ \|u-v_h \|_V  + \sup_{\mu_h \in Q_h}\dfrac{(\bb{2} - \bh{2})(v_h,\mu_h)}{\|\mu_h \|_Q} \right] \right\}.
\end{align*}
By applying this theorem to \Cref{pb:discr_SPpb}, we obtain
\begin{align*}
    \|u-u_h \|_V 
    \leq C(1+\alpha^{-1}) \Big[ &C'(1 + \gamma)(2 + (\beta_2)^{-1}) \inf_{v_h \in V_h} \|u-v_h \|_V  \\
    & + \inf_{\mu_h \in Q_h} \left( \|\lambda - \mu_h \|_Q + \sup_{v_h \in V_h} \dfrac{(\bb{1} - \bh{1})(v_h,\mu_h)}{\|v_h \|_V} \right) \Big].
\end{align*}
We notice that, given $v_h \in V_h$ and $\mu_h \in Q_h$ 
\begin{align*}
    (\bb{1} - \bh{1})(v_h,\mu_h) 
    &= \left(\psi(\mu_h) - \psi_h(\mu_h) ,v_h \right)_{0,\Omega_2}
    \leq \|\psi(\mu_h) - \psi_h(\mu_h) \|_{0,\Omega_2} \| v_h\|_{0,\Omega_2} \\
    &\leq \|\psi(\mu_h) - \psi_h(\mu_h) \|_{1,\Omega_2} \| v_h\|_{1,\Omega}.
\end{align*}
Moreover, by the Céa Lemma \cite[eq. 4.10]{quarteroni2020numerical}
\begin{align*}
    \|\psi(\mu_h) - \psi_h(\mu_h) \|_{1,\Omega_2} 
    &\leq \inf_{s_h \in Z_h} \|\psi(\mu_h) - s_h \|_{1,\Omega_2} \\
    &\leq \|\psi(\mu_h) -\psi(\lambda) \|_{1,\Omega_2} + \inf_{s_h \in Z_h} \|\psi(\lambda) - s_h \|_{1,\Omega_2},
\end{align*}
where $\lambda$ is the Lagrange multiplier associated with a solution of \Cref{pb:A-BLM/FD}.
Then, exploiting the identification $z = \psi(\lambda)$ and the definition of $\psi(\cdot)$ (\cref{eq:def_psi}) combined with the trace inequality \cite{salsa}, we conclude that
\begin{align*}
\|\psi(\mu_h) - \psi_h(\mu_h) \|_{1,\Omega_2} 
&\leq  C_{Tr}\|\lambda -\mu_h \|_{-\frac{1}{2}, \Gamma} + \inf_{s_h \in Z_h} \|z - s_h \|_{1,\Omega_2}.
\end{align*}
By collecting the latter results, we obtain the thesis.\\
\end{proof}

%% file: chapters_A_FD/inexact_int.tex
\section{The impact of inexact integration}
\label{sec:inexact_int}
For the sake of clarity, we rewrite here \Cref{pb:A-BLM/FD_discr} in a more compact form.\\

\noindent
\textit{Find} $u_h \in V_h$, $z_h \in Z_h$ \textit{ and } $\lambda_h \in Q_h$ \textit{ such that}
\begin{equation*}
    \begin{cases}
    a\left( u_h , v_h\right)  + c\left( v_h , z_h \right) = \left( f , v_h \right)_{0,\Omega} & \forall \, v_h \in V_h, \\
    a_z\left( z_h , s_h \right) = \langle \lambda_h, s_h \rangle & \forall \, s_h \in Z_h, \\
    \bb{2}\left( u_h,\mu_h  \right) = \langle \mu_h ,g \rangle & \forall \, \mu_h \in Q_h, \\
    \end{cases}
\end{equation*}

\noindent
where $a(\cdot,\cdot)$ and $\bb{2}(\cdot,\cdot)$ are the ones defined in \Cref{sec:A-BLM/FD} and
\begin{align*}
c(u_h,z_h) &=\left( u_h , z_h\right)_{0,\Omega_2 } \quad \forall \, (u_h,z_h)\in V_h \times Z_h, \\
a_z(z_h,s_h) &=\left( z_h , s_h\right)_{1,\Omega_2 } \quad \forall \, z_h,s_h \in  Z_h.
\end{align*}

\begin{figure}
\centering
\begin{tikzpicture}
    \node[anchor=south west,inner sep=0] (img) at (0,0) {\includegraphics[width=1\textwidth]{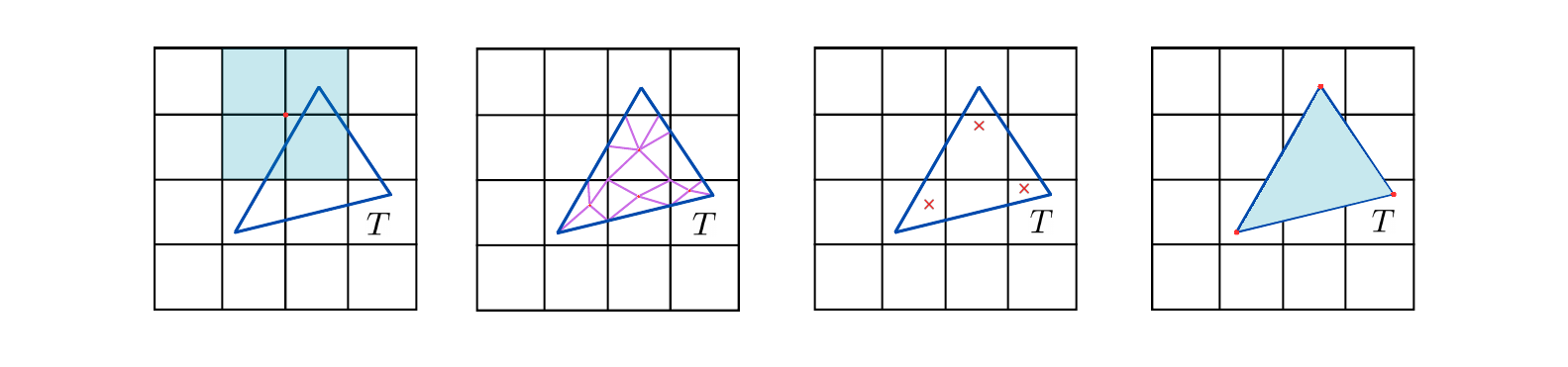}};
    \begin{scope}[x={(img.south east)},y={(img.north west)}]
        \node at (0.183,0.07) {(a)};
    \end{scope}
    \begin{scope}[x={(img.south east)},y={(img.north west)}]
        \node at (0.39,0.07) {(b)};
    \end{scope}
    \begin{scope}[x={(img.south east)},y={(img.north west)}]
        \node at (0.605,0.07) {(c)};
    \end{scope}
    \begin{scope}[x={(img.south east)},y={(img.north west)}]
        \node at (0.82,0.07) {(d)};
    \end{scope}
\end{tikzpicture}
\caption{Two-dimensional example of non-matching grids. The black grid in the background represents the triangulation $\TriaOmega$ while the blue triangle $T$ is one element of $\TriaOmegaDue$. In (a) we show the compact support of the background test function related to the red dot. It intersects only partially the element $T$. In (b) we show a possible sub-partition of $T$ needed for computing the integral exactly. In (c) we show the quadrature nodes of the chosen quadrature rule for $\TriaOmegaDue$ used in the approximation technique \ref{tech:InexQuad}. In (d) we show the support of the interpolant $\Pi_T(v_h)$ that substitutes the background test function in the approximation technique \ref{tech:Interp}.}
\label{fig:mesh_intersection}
\end{figure}

In the bilinear form $c(\cdot,\cdot)$, we notice that it is necessary to compute integrals of a function defined on the triangulation $\TriaOmega$, over the domain $\Omega_2$, which is instead associated with $\TriaOmegaDue$.
This task can be challenging, since the two triangulations are independent of each other.
Indeed, as shown in \Cref{fig:mesh_intersection}(a), a single element $T$ of $\TriaOmegaDue$ may overlap with more than one element of the background mesh $\TriaOmega$.
Therefore, it becomes necessary to integrate over each element $T$ the product between a polynomial $z_h$ and a piecewise polynomial $v_h$.

This issue is common to many immersed methods involving overlapping meshes. In \cite{MeshInstersection_Boffi}, the authors present different approaches to deal with this task.
In general, two main approaches are possible: one consists in computing the integrals exactly by introducing a \textit{sub-partition} of $T$ conforming to $\TriaOmega$ (\Cref{fig:mesh_intersection}(b)), while in the other the integral is suitably approximated.
An analogous discussion holds for $b_2(\cdot,\cdot)$, where the integration is over the boundary elements $L \in \TriaGamma$.

In this work, we opt for the second approach as it is generally less computationally expensive and easier to implement.  In particular, two possible approximation techniques will be presented in \Cref{sec:quad_err}.
However, for the sake of generality, throughout this section we continue the analysis by referring to generic approximations denoted by $\Tilde{c}(\cdot,\cdot)$ and  $\Tb{2}(\cdot,\cdot)$.
Such approximations introduce a quadrature error. In what follows, we investigate whether this error may compromise the global convergence of the method.

\noindent
Given $ v_h \in V_h$, $s_h \in Z_h$ and $\mu_h \in Q_h$, we define the global quadrature errors  as follows
\begin{align}
\label{eq:quad_err}
E^c\left( s_h , v_h\right) &= (c - \Tilde{c})( v_h , s_h),
 \\
E^b\left(\mu_h , v_h\right) &=(\bb{2}-\Tb{2})( v_h , \mu_h).
\end{align}

\noindent
By using the notation introduced above, the approximated problem reads:
\begin{problem}
\label{pb:A-BLM/FD_inex}
Find $u_h \in V_h$, $z_h \in Z_h$ and $\lambda_h \in Q_h$ such that
\begin{equation*}
    \begin{cases}
    a\left(u_h , v_h\right) + \Tilde{c}\left( v_h , z_h \right) = \left( f , v_h \right)_{0,\Omega} & \forall \, v_h \in V_h, \\
    a_z\left( z_h , s_h \right) = \langle \lambda_h, s_h \rangle & \forall \, s_h \in Z_h ,\\
    \Tb{2}\left( u_h ,\eta_h \right) = \langle \eta_h , g\rangle & \forall \, \eta_h \in Q_h. \\
    \end{cases}
\end{equation*}
\end{problem}
\noindent
As done for the other formulations, we recast this problem under the framework of \GspPb{s}.

\begin{problem}
\label{pb:inex_SPpb}
Find $u_h \in V_h$ and $\lambda_h \in Q_h$ such that
\begin{equation*}
    \begin{cases}
    a\left(u_h , v_h\right) + \Tilde{c}\left(  v_h ,\psi_h(\lambda_h) \right) = \left( f , v_h \right)_{0,\Omega} & \forall \, v_h \in V_h, \\
    \Tb{2}\left( u_h ,\eta_h \right) = \langle \eta_h , g \rangle & \forall \, \eta_h \in Q_h. \\
    \end{cases}
\end{equation*}
\end{problem}

\noindent
As previously done for \Cref{pb:discr_SPpb}, also in this case we leverage the theory of \GspPb{s}. 
Therefore, the conditions that guarantee the existence and stability of $u_h$, solution of \Cref{pb:inex_SPpb}, coincide with \cref{itm:1,itm:2,itm:3,itm:4},  provided that we replace $\bh{1}(\cdot,\cdot)$ by $\Tbh{1}(\cdot,\cdot) = \Tilde{c}(\cdot,\psi_h(\cdot))$, $\bb{2}(\cdot,\cdot)$ by $\Tb{2}(\cdot,\cdot)$, and we redefine the kernels $\Khh{i}$, accordingly.
We will denote such modified versions by \cref{itm:1bis,itm:2bis,itm:3bis,itm:4bis}, and the correspondent positive constants by $\Tilde{\alpha}, \Tilde{\beta}_{1,h}$, and $\Tilde{\beta}_2$.\refstepcounter{condBis}\label{itm:1bis} \refstepcounter{condBis}\label{itm:2bis} \refstepcounter{condBis}\label{itm:3bis} \refstepcounter{condBis}\label{itm:4bis}

In order to establish the well-posedness of \Cref{pb:inex_SPpb}, suitable bounds for the global quadrature errors $E^c(\cdot,\cdot)$ and $E^b(\cdot,\cdot)$ are needed. Given the generality of the present analysis, we first formulate an abstract result under appropriate assumptions on these terms.
In \Cref{sec:quad_err},  we derive these estimates explicitly for both approximation techniques and show that they satisfy the following assumption.
\begin{assumption}
\label{ass:quad_err}
    We assume that there exist two positive functions $K_c(h_2) =$ o$(h_2)$ and $K_b(h_2)=$ o$(1)$ as $h_2 \rightarrow 0$, such that, for all $ v_h \in V_h$, $s_h \in Z_h$ and $\mu_h \in Q_h$
    \begin{align*}
        | E^c( s_h , v_h) | &\leq K_c( h_2) \: \|s_h\|_{0,\Omega_2} \: | v_h |_{1,\Omega_2}, \\ 
        | E^b(\mu_h , v_h) | &\leq K_b( h_2) \:  \|\mu_h\|_Q \: \| v_h \|_V.
    \end{align*}
\end{assumption}

\noindent
Moreover, we need the following lemma.
\begin{lemma}
\label{lm:kernel2_inex}
Under the assumptions of \Cref{lm:kernel2}, together with \Cref{ass:quad_err}, for $h_2$ sufficiently small, the following kernel inequality holds
\[
\forall \, s_h \in Z_h \backslash \{0\} \quad \exists \, v_h \in V_h  \quad \Tilde{c}\left( s_h , v_h \right) > 0.
\] 
\end{lemma}

\begin{proof}
Through the same steps described in the proof of \Cref{lm:kernel2}, given $s_h \in Z_h$ we are able to define through the extension operator $\mathcal{E} : H^1(\Omega_2) \to H_{\Gamma_D}^1(\Omega)$ the best approximation $v_h \in V_h$ of the extension of $s_h$.
Then, exploiting the proof of \Cref{lm:kernel2} and \Cref{ass:quad_err}, we have
\begin{align*}
    \Tilde{c}\left( s_h , v_h \right) &\geq c\left( s_h , v_h \right) - \left| c\left( s_h , v_h \right) - \Tilde{c}\left( s_h , v_h \right) \right| \\
    &\geq \|s_h \|_{0,\Omega_2}^2 \left( 1 - C \frac{h}{h_{2}}\sqrt{h_2^{2}+ C_I^2 } \right) - K_c( h_2) \: \|s_h\|_{0,\Omega_2} \: | v_h |_{1,\Omega_2}.
\end{align*}
Moreover, thanks to the continuity of $\mathcal{E}$ and the inverse inequality in $\TriaOmegaDue$ \ref{ass:inv_ineq} 
\[
|v_h |_{1,\Omega_2} \leq C |v |_{1,\Omega} \leq C \| v \|_{1,\Omega} \leq C' \|s_h \|_{1,\Omega_2} \leq C' \: h_2^{-1} \sqrt{h_2^{2}+ C_I^2 }  \|s_h \|_{0,\Omega_2}.
\]
Therefore,
\begin{align*}
    \Tilde{c}\left( s_h , v_h \right) 
    &\geq 
    \|s_h \|_{0,\Omega_2}^2 \left[ 1 - C \frac{h}{h_{2}}\sqrt{h_2^{2}+ C_I^2 }  - o(1) \right].
\end{align*}
Assuming both $\dfrac{h}{h_{2}}$ and $h_2$ are sufficiently small, the proof is concluded.\\
\end{proof}

As in \Cref{sec:FEM_discr}, \cref{itm:1bis} is taken as an assumption. In \Cref{sec:infsup_test}, we will present a numerical test to investigate its validity.

\begin{assumption}
\label{ass:cond1_inex}
    We assume that the inf-sup condition for $a(\cdot,\cdot)$, i.e. \cref{itm:1bis}, holds for some positive constant $\Tilde{\alpha}$ independent of $h$.
\end{assumption}

\begin{theorem}
\label{th:ExUn_inex}
    Suppose that the same regularity hypotheses of \Cref{th:equivalence_P1-P2} hold, \Cref{ass:exact,ass:quad_err,ass:cond1_inex} are satisfied, and that $h/h_2$ and $h_2$ are small enough to guarantee \Cref{lm:kernel2_inex} and the \textit{inf-sup} stability of the pair $V_h$-$Q_h$.
    Then, \Cref{pb:A-BLM/FD_inex} has a unique solution $\left(u_h ,z_h, \lambda_h \right) \in V_h \times Z_h \times Q_h$.
\end{theorem}

\begin{proof}
To prove this theorem, we simply have to check the validity of \cref{itm:3bis,itm:4bis} since \cref{itm:1bis} already holds thanks to \Cref{ass:cond1_inex}, and, once \cref{itm:3bis,itm:4bis} are proved, \cref{itm:2bis} can be proved using the same arguments as for \cref{itm:2} in the proof of \Cref{th:ExUn_exact}.

\noindent
Let us first focus on \cref{itm:3bis}.
We recall the operator $S_h : Q_h \to (Z_h)^*$ such that given $\mu_h \in Q_h$
\[ 
\prescript{}{*}{\langle} S_h(\mu_h), s_h \rangle = \langle \mu_h , s_h \rangle \quad \forall \, s_h \in Z_h.
\]
Thanks to \Cref{ass:kernel1}, the operator $S_h$ is injective and since $Q_h$ is finite dimensional, the inverse of $S_h$ is well-defined on its image, and it is bounded. Therefore, the following $h$-dependent bound can be obtained for an arbitrary $\mu_h \in Q_h$
\begin{align*}
\|\mu_h \|_Q &\leq C_h \|S_h(\mu_h) \|_* = C_h \sup\limits_{s_h \in Z_h} \dfrac{\langle \mu_h,s_h \rangle}{\|s_h \|_Z } = C_h \sup\limits_{s_h \in Z_h} \dfrac{\left( \psi_h(\mu_h),s_h \right)_{1,\Omega_2}}{\|s_h \|_Z } = C_h \|\psi_h(\mu_h) \|_Z.
\end{align*}
Similarly to what we have done in the case without inexact integration, we now define the operator $\Tilde{H}_h: Z_h \to (V_h)^*$ such that given $s_h \in Z_h$
\[
\prescript{}{*}{\langle} \Tilde{H}_h(s_h), v_h \rangle = \Tilde{c}\left( s_h , v_h \right) \quad \forall \, v_h \in V_h.
\] 
Thanks to \Cref{lm:kernel2_inex}, the operator $\Tilde{H}_h$ is injective, and using arguments analogous to those employed for the operator $S_h$, we can prove \cref{itm:3bis}, further developing the latter $h$-dependent bound
\begin{align*}
\|\mu_h \|_Q \leq C_h \|\psi_h(\mu_h) \|_Z \leq \Tilde{C}_h \| \Tilde{H}_h\left(\psi_h(\mu_h)\right)\|_* = \Tilde{C}_h \sup\limits_{v_h \in V_h} \dfrac{\Tilde{c}\left( \psi_h(\mu_h), v_h \right)}{\|v_h \|_V }.
\end{align*}
We conclude the proof by discussing \cref{itm:4bis}.
By hypothesis, $h/h_2$ is sufficiently small for \cref{itm:4} to hold. Therefore exploiting \Cref{ass:quad_err}, we can conclude
\begin{align*}
    \inf_{\mu_h \in Q_h} \sup_{v_h \in V_h} \dfrac{\Tb{2}(v_h,\mu_h)}{ \|v_h\|_V \|\mu_h \|_Q} &\geq \inf_{\mu_h \in Q_h} \sup_{v_h \in V_h} \left[ \dfrac{\bb{2}(v_h,\mu_h)}{ \|v_h\|_V \|\mu_h \|_Q}
    - \dfrac{|\bb{2}(v_h,\mu_h) - \Tb{2}(v_h,\mu_h)|}{ \|v_h\|_V \|\mu_h \|_Q}\right] \\
    &\geq \inf_{\mu_h \in Q_h} \sup_{v_h \in V_h} \left[ \dfrac{\bb{2}(v_h,\mu_h)}{ \|v_h\|_V \|\mu_h \|_Q}
    - K_b(h_2) \right] \\
    &\geq \beta_2 - K_b(h_2).
\end{align*}
Then, for $h_2$ small enough, we can find $\Tilde{\beta}_2 >
0$ s.t. \cref{itm:4bis} is satisfied for every smaller value of $h_2$.\\
\end{proof}

\subsection{Quadrature error estimates}
\label{sec:quad_err}
In the previous section, we introduced generic approximations for the bilinear forms $c(\cdot,\cdot)$ and $\bb{2}(\cdot,\cdot)$. 
In this section, we present two different approaches for approximating these terms. For each approach, we also derive estimates for the global quadrature errors $E^c(\cdot,\cdot)$ and $E^b(\cdot,\cdot)$, so that we can fall within \Cref{ass:quad_err} made in the previous section.

The two techniques presented share the same underlying idea: relying on classical quadrature formulas defined on $\TriaOmegaDue$ and $\TriaGamma$, designed to integrate polynomials exactly. The two approaches differ, however, in the function to which the quadrature rule is applied.
In what follows, we introduce the approaches for the bilinear form $c(\cdot,\cdot)$, but analogous considerations can be made for $\bb{2}(\cdot,\cdot)$.
We denote by $\{ (p_k, \omega_k)\}^K_{k=1}$ a quadrature rule defined on $\TriaOmegaDue$.
If $r_V$ and $r_Z$ are the polynomial degrees selected for the spaces $V_h$ and $Z_h$, respectively, we assume $\{ (p_k, \omega_k)\}^K_{k=1}$ to be of order $\operatorname{max}\{r_V +r_Z$, $2r_Z\}$. Given an element $T \in \TriaOmegaDue$, we denote by  $\mathbb{P}_{r_Z}(T)$ the set of polynomials of degree $r_Z$ on the element $T$ and $\Pi_T(v_h) \in \mathbb{P}_{r_Z}(T)$ the  degree-$r_Z$ interpolant on $T$ of the background function $v_h \in V_h$ on $T$. Then, we can approximate $c(\cdot,\cdot)$ in the following alternative ways:

\renewcommand{\labelenumi}{(\alph{enumi})}
\renewcommand{\theenumi}{(\alph{enumi})}
\begin{enumerate}[align=left]
    \item \label{tech:InexQuad} Inexact quadrature technique: in the first technique, we apply $\{ (p_k, \omega_k)\}^K_{k=1}$ to the piecewise polynomial function resulting from the product of the background function $v_h$ and the test function $z_h$ \cite{MeshInstersection_Boffi}. Since the integrand is not a polynomial in $T$, the quadrature formula becomes inexact (\Cref{fig:mesh_intersection} (c)).
    \[ \Tilde{c}^{(a)}(v_h,s_h) = \sum_{T \in \TriaOmegaDue} |T| \sum_{k=1}^K \omega_k \: v_h(p_k) s_h(p_k) \qquad  \forall \,(v_h,s_h) \in V_h \times Z_h,\] 
    \item \label{tech:Interp} Interpolation technique: in the second technique, instead, we integrate an interpolation of $v_h$ conforming to $\TriaOmegaDue$. In this way, we can choose a quadrature formula that computes the integral exactly, but the integral itself becomes an approximation (\Cref{fig:mesh_intersection} (d)).
    \begin{align*}
    \Tilde{c}^{(b)}(v_h,s_h) &= \sum_{T \in \TriaOmegaDue} \left( \Pi_T(v_h) , s_h\right)_{0,T} \\
    &= \sum_{T \in \TriaOmegaDue} |T| \sum_{k=1}^K \omega_k \: \Pi_T(v_h)(p_k) s_h(p_k) \qquad \forall \, (v_h,s_h)\in V_h \times Z_h .
    \end{align*}
\end{enumerate}
Following the same logic, we can define $\{ (p^\Gamma_k, \omega^\Gamma_k)\}^{K_\Gamma}_{k=1}$ quadrature rule for $\TriaGamma$, the interpolator $\Pi_L(\cdot)$ for each element $L\in \TriaGamma$, and present the bilinear forms $\Tb{2}^{(a)}(\cdot,\cdot)$ and $\Tb{2}^{(b)}(\cdot,\cdot)$, approximations of $\bb{2}(\cdot,\cdot)$.

Prior to proving the actual estimates for both approaches, we report some useful results. 
The following lemma requires $V_h$ to be a piecewise linear continuous finite element space. 
Since this choice limits the overall convergence rate to order 1, from now on we will consider $Z_h$ and $Q_h$ as piecewise linear continuous finite element spaces as well.
\begin{lemma}
\label{prop:BG_lemma}
\cite[Lemma 2]{boffi_quadrature_error}
Let $T$ be an element of $\TriaOmegaDue$ such that it is not entirely included in any element of $\TriaOmega$, and $v_h$ be a piecewise linear function defined on $\TriaOmega$. Then, $v_h \in H^{1+s}(T)$ for $0 \leq s < 1/2$ and 
\[
| v_h |_{1+s,T} \leq \frac{C}{ 1 - 2s} | v_h |_{1,T}.
\]
\end{lemma}
\begin{remark}
    The previous lemma is stated only for $d=2$, but it extends directly to $d=3$, provided that the subdomains on which $\nabla v_h$ is constant are polyhedra \cite{DuranGastaldi_lemma2,lions_NonHomBound}.
\end{remark}
\begin{proposition}
\label{prop:norm_-1/2}
Let us consider $L \in \TriaGamma$ and let $\mu_h$ be a discrete function in $Q_h$. 
Then
\[
\| \mu_h \|_{0,L} \leq C h_2^{-1/2} \mTrNorm{\mu_h}{L}.
\]
\end{proposition}

\begin{proof}
Let $\hat{L}$ be the reference element for triangulation $\TriaGamma$ and $F_L$ a linear function mapping $\hat{L}$ into $L$. We define $\hat{\mu}_h$ by $\hat{\mu}_h(\hat{x}) = \mu_h(x)$ where $x = F_L(\hat{x})$ $\forall \, \hat{x} \in \hat{L}$.
Then, thanks to the norm transformation on boundary elements and the equivalence of the norms in finite dimensional spaces, for $d = 2,3$, we have
\begin{align*}
\| \mu_h \|_{0,L} &\leq C \: h^{(d-1)/2}_{2} \| \hat{\mu}_h \|_{0,\hat{L}} 
\leq C' \: h^{(d-1)/2}_{2} \mTrNorm{\hat{\mu}_h}{\hat{L}} 
\leq C' \: h^{(d-1)/2}_{2} \sup_{\hat{\gamma}\in \Trspa{\hat{L}} } \dfrac{\langle \hat{\mu}_h , \hat{\gamma} \rangle_{\hat{L}}}{ \TrNorm{\hat{\gamma}}{\hat{L}} } \\
&\leq C'' \: h^{(d-1)/2}_{2} \sup_{\hat{\gamma}\in H^{\frac{1}{2}}(\hat{L}) } \dfrac{\left( \hat{\mu}_h , \hat{\gamma} \right)_{0,\hat{L}}}{ \|\hat{\gamma} \|_{0,\hat{L}} } 
\leq \Tilde{C}' \: h^{(d-1)/2}_{2} \sup_{\gamma\in H^{\frac{1}{2}}(L) } \dfrac{h_{2}^{-(d-1)} \left( \mu_h , \gamma \right)_{0,L}}{ \|\hat{\gamma} \|_{0,\hat{L}}} \\
&\leq \Tilde{C}' h_{2}^{-(d-1)/2} \:\sup_{\gamma\in H^{\frac{1}{2}}(L) } \dfrac{ \langle \mu_h , \gamma \rangle_{L}}{ \|\hat{\gamma} \|_{0,\hat{L}} }.
\end{align*}
To conclude the proof, we have to bound from below $\|\hat{\gamma} \|_{0,\hat{L}}$ with respect to $\TrNorm{\gamma}{L}$.
To do so, we have to distinguish between the two- and three-dimensional cases.\\
For $d=3$, we can apply the norm transformation and \cite[Th.4.4.2]{boundary_elem}, concluding that
\begin{align*}
    \|\hat{\gamma} \|_{0,\hat{L}} \geq C \: h_2^{-1/2} \TrNorm{\gamma}{L}.
\end{align*}
Therefore,
\begin{align*}
    \| \mu_h \|_{0,L} 
    &\leq \Tilde{C}'' h_{2}^{-1} \:\sup_{\gamma\in H^{\frac{1}{2}}(L) } \dfrac{ \langle \mu_h , \gamma \rangle_{L}}{ h_2^{-1/2} \TrNorm{\gamma}{L} } = \Tilde{C}'' \: h_2^{-1/2} \mTrNorm{\mu_h}{L}.
\end{align*}
For $d=2$, instead, since we have assumed $\TriaGamma$ as the set of external edges of $\TriaOmegaDue$,
for each boundary element $L$, there exists only one element $T\in\TriaOmegaDue$ having $L$ as boundary.
We then introduce a new coordinate system $(\eta,\zeta)$ centred at one end of $L$, where the $\eta$-axis aligns with the direction of $L$ while we consider the $\zeta$-axis as the perpendicular direction pointing inward to the domain $\Omega_2$. This allows us to extend the function $\gamma$, which lives only on $L$, over the whole element $T$: in particular, we define $\gamma_e : T \to \mathbb{R}$ as the constant extension of $\gamma$ along the $\zeta$ direction. This means that for an arbitrary point $(x,y)\in L$
\[
\gamma(x,y) = \gamma_e(\eta(x,y),\zeta) \quad \forall \, \zeta \in \mathbb{R}.
\]
Since the width of $T$ can be controlled by $h_2$, i.e. $h_T < C h_2$ for some $C>0$, the following estimate holds
\begin{align*}
    \| \gamma_e \|_{0,T} &
    \leq \sqrt{\int_{0}^{h_T} \left[\int_{0}^{|L|} \gamma_e^2(\eta,\zeta) d\eta \right]d\zeta} =
    \sqrt{\int_{0}^{h_T} \| \gamma\|_{0,L}^2 d\zeta}
    = C^{1/2} h_2^{1/2} \| \gamma\|_{0,L}.
\end{align*}
Then, exploiting the norm transformation on boundary elements and the results in \cite{inv_ineq}
\begin{align*}
    \|\hat{\gamma} \|_{0,\hat{L}} \geq C h_2^{-1/2}\| \gamma \|_{0,L} \geq \Tilde{C} h_2^{-1/2} h_2^{-1/2} \| \gamma_e \|_{0,T} \geq \Tilde{C} h_2^{-1} h_2 \| \gamma_e \|_{1,T}
    \geq \Tilde{C} \| \gamma \|_{\frac{1}{2},L}.
\end{align*}
Therefore, the statement for the two-dimensional case follows by the same arguments used in the three-dimensional case.\\
\end{proof}

We are now ready to state the main theorem concerning the estimates of the global quadrature errors.
As will become clear in the proof, which follows the strategy proposed in \cite{boffi_quadrature_error}, for $d=2$ the estimates are derived for both approximation techniques \ref{tech:InexQuad} and \ref{tech:Interp}, while for $d=3$ they are proved only for technique \ref{tech:Interp}.
\begin{theorem}
\label{th:quad_err}
Let $V_h$, $Z_h$ and $Q_h$ be piecewise linear continuous finite element spaces. Let $\{ (p_k, \omega_k)\}^K_{k=1}$ and $\{ (p^\Gamma_k, \omega^\Gamma_k)\}^{K_\Gamma}_{k=1}$ be quadrature rules on $\TriaOmegaDue$ and $\TriaGamma$, respectively, with non-negative weights and exact for quadratic polynomials.
Then, for $d=2$, the following estimates hold true for both approximation techniques \ref{tech:InexQuad} and \ref{tech:Interp}. Moreover, for the approximation technique \ref{tech:Interp}, they also hold for $d=3$.
\begin{align*}
| E^c(s_h,v_h) | &\leq C h_2^{3/2} |\log \: h_2 | \: \|s_h\|_{0,\Omega_2} \: | v_h |_{1,\Omega_2}  & \forall \, (s_h,v_h) \in Z_h \times V_h,\\ 
| E^b(\mu_h,v_h) | &\leq C h_2^{1/2} |\log \: h_2 | \: \|\mu_h\|_{-\frac{1}{2},\Gamma} \: \| v_h \|_{1,\Omega} & \forall \, (\mu_h,v_h) \in Q_h \times V_h.
\end{align*}
\end{theorem}

\begin{proof}
Let us start by proving the estimate for $E_T^c(s_h,v_h)$, the quadrature error related to the bilinear form $c(\cdot,\cdot)$  on a single element $T \in \TriaOmegaDue$ for some $s_h \in Z_h$ and $v_h \in V_h$.
Should $T$ be entirely contained in only one element of $\TriaOmega$, then both strategies would compute the integral exactly, implying $E_T^c(s_h,v_h) = 0$.
Therefore, we can only focus on the elements $T \in \TriaOmegaDue$ that overlap with multiple underlying elements of $\TriaOmega$.

We first analyse the approximation strategy \ref{tech:InexQuad} for $d=2$. We can notice that the error can be decomposed as
\begin{align*}
E_T^c(s_h,v_h) &= \left( v_h , s_h\right)_{0,T } - |T| \sum_{k=1}^K \omega_k \: v_h(p_k) s_h(p_k) \\
&=\underbracket[0.5pt][1pt]{\left(v_h - v_I, s_h\right)_{0,T }}_{(\text{i})}
+ \underbracket[0.5pt][1pt]{\left(v_I, s_h\right)_{0,T } - |T| \sum_{k=1}^K \omega_k \: v_I(p_k) s_h(p_k) }_{(\text{ii})}
- \underbracket[0.5pt][1pt]{|T| \sum_{k=1}^K \omega_k \: (v_h(p_k)-v_I(p_k)) s_h(p_k)}_{(\text{iii})},
\end{align*}
where we define $v_I = \Pi_T(v_h)\in \mathbb{P}_1(T)$.
Let us focus on one term at a time:

\noindent
(i) \: Applying the classical interpolator error estimate and \Cref{prop:BG_lemma}, for $0\leq s < 1/2$ we have
\begin{align*}
    |\left(v_h - v_I , s_h \right)_{0,T} | 
    &\leq \| s_h\|_{0,T}  \: \| v_h -v_I\|_{0,T} \leq C  \:h_2^{1+s} \: \| s_h\|_{0,T} \:  |v_h|_{1+s , T} \\
    &\leq C' \dfrac{h_2^{1+s}}{1 -2s}\| s_h\|_{0,T} \: |v_h|_{1 , T}.
\end{align*}

\noindent
Due to the exactness of the quadrature formula $\{ (p_k, \omega_k)\}^K_{k=1}$, (ii) is exactly zero.\\

\noindent
(iii) \: Concerning the last term:
\begin{align*}
    \Big| |T| \sum_{k=1}^K \omega_k \: \left(v_h(p_k)-v_I(p_k)\right) s_h(p_k) \Big| 
    &\leq \left[ |T| \sum_{k=1}^K \omega_k \: \left( s_h(p_k) \right)^2 \right]^{1/2} \: \left[ |T| \sum_{k=1}^K \omega_k \: \left(v_h(p_k)-v_I(p_k)\right)^2 \right]^{1/2} \\ 
    &\leq |T|^{1/2} \| s_h \|_{0,T} \:  \| v_h - v_I \|_{\infty,T}.
\end{align*}
Recalling the interpolation error in $L^\infty$-norm \cite[Cor. 4.4.24] {brenner2007mathematical}
\[
\| v - \mathcal{I}^h v \|_{\infty,D} \leq C h^{m-\frac{d}{p} } \: |v|_{W^m_p(D)},
\]
where $d$ is the spatial dimension, and since $|T| \leq C' h_{2}^{2} $, for $C'>0$ independent of $h_2$, we can conclude that
\begin{align*}
\Big| |T| \sum_{k=1}^K \omega_k \: \left(v_h(p_k)-v_I(p_k)\right) s_h(p_k) \Big|  
&\leq C \:|T|^{1/2}\: h_2^{s} \: \| s_h \|_{0,T} \:  | v_h |_{1+s,T} \\
&\leq C'' \dfrac{h_2^{1+s}}{1-2s} \:  \| s_h \|_{0,T} \:  | v_h |_{1,T}.
\end{align*}
By summing up all the contributions, and by taking $ s = \frac{1}{2} + \frac{1}{\log \: h_2} $, we obtain an estimate for the local error $E^c_T(s_h,v_h)$:
\begin{align*}
    |E^c_T(s_h,v_h)| &\leq \Tilde{C} \dfrac{h_2^{1+s}}{1-2s} \| s_h \|_{0,T} \:  | v_h |_{1,T} 
    \leq \Tilde{C}' h_2^{3/2} |\log \: h_2| \| s_h \|_{0,T} \:  | v_h |_{1,T}.
\end{align*}
To conclude the first part of the proof, we sum over all the elements $T$ in $\TriaOmegaDue$, thus obtaining the corresponding global estimate.

On the other hand, if we adopt the approximation strategy \ref{tech:Interp}, then
\[
E_T^c(s_h,v_h) = \left(v_h - \Pi_T(v_h), s_h\right)_{0,T},
\]
which is exactly term (i) seen above. Using the same arguments, we can obtain also for this approximation strategy the same bound for $E^c(s_h,v_h)$ both in dimension $d=2$ and $d=3$.

We now move to the second part of the proof, regarding $E^b(\cdot,\cdot)$. As in the previous case, we start by proving the estimate for $E_L^b(\mu_h,v_h)$, the quadrature error on a single edge $L\in \TriaGamma$ for some $\mu_h \in Q_h$ and $v_h \in V_h$ . By similar arguments used in the first part of the proof, for both strategies we can focus just on the elements $L\in \TriaGamma$ that overlap with more than one underlying elements.
We start considering the approximation strategy \ref{tech:InexQuad} for $d=2$. We can notice that the error can be decomposed as

\begin{align*}
E_L^b(\mu_h,v_h) &=\langle \mu_h,v_h \rangle_{L} - |L| \sum_{k=1}^{K^\Gamma} \omega^\Gamma_k \: v_h(p^\Gamma_k) \mu_h(p^\Gamma_k) \\
&= \underbracket[0.5pt][1pt]{\langle \mu_h,v_h - v_I\rangle_{L}}_{(\text{i})}
+ \underbracket[0.5pt][1pt]{\langle \mu_h , v_I\rangle_{L} - |L| \sum_{k=1}^{K_\Gamma} \omega^\Gamma_k \: v_I(p^\Gamma_k) \mu_h(p^\Gamma_k) }_{(\text{ii})}
- \underbracket[0.5pt][1pt]{|L| \sum_{k=1}^{K^\Gamma} \omega^\Gamma_k \: (v_h(p^\Gamma_k)-v_I(p^\Gamma_k)) \mu_h(p^\Gamma_k)}_{(\text{iii})}, 
\end{align*}
where we define $v_I = \Pi_T(v_h) \in \mathbb{P}_1(T)$ with $T$ element of $\TriaOmegaDue$ having $L$ as external boundary.
Let us focus on one term at a time:

\noindent
(i) \: Exploiting the definition of $\TrNorm{\cdot}{L}$ (\Cref{sec:notation}) and \Cref{prop:BG_lemma}, for $0\leq s < 1/2$ we have
\begin{align*}
    | \langle \mu_h,v_h - v_I\rangle_{L} | 
    &\leq \| \mu_h\|_{-\frac{1}{2},L} \: \| v_h -v_I \|_{\frac{1}{2},L} 
    \leq \| \mu_h\|_{-\frac{1}{2},L} \: \| v_h -v_I \|_{1,T} \\
    &\leq C \| \mu_h\|_{-\frac{1}{2},L} \: h_2^s \:| v_h |_{1+s,T} 
    \leq \dfrac{C'}{1-2s}  h_2^s \: \| \mu_h\|_{-\frac{1}{2},L}  \:| v_h |_{1,T}. 
\end{align*}

\noindent
Due to the exactness of the quadrature formula $\{ (p^\Gamma_k, \omega^\Gamma_k)\}^{K_\Gamma}_{k=1}$, (ii) is zero.\\

\noindent
(iii) \: Concerning the last term:
\begin{align*}
    \left| |L| \sum_{k=1}^{K^\Gamma} \omega^\Gamma_k \: (v_h(p^\Gamma_k)-v_I(p^\Gamma_k)) \mu_h(p^\Gamma_k) \right| 
    &\leq \left[ |L| \sum_{k=1}^{K^\Gamma} w_k^\Gamma \left( \mu_h(p_k^\Gamma) \right)^2 \right]^{1/2} \: \left[ |L| \sum_{k=1}^{K^\Gamma} w_k^\Gamma \left( v_h(p_k^\Gamma) -v_I(p_k^\Gamma) \right)^2 \right]^{1/2} \\
    & \leq C |L|^{1/2} \| \mu_h\|_{0,L} \:  \| v_h - v_I\|_{\infty,T}.
\end{align*}
Due to \Cref{prop:norm_-1/2}, the $L^\infty$-norm error estimate \cite[Cor. 4.4.24]{brenner2007mathematical}, and assuming $|L|\leq C' h_2$, for some $C'>0$ independent of $h_2$,
\begin{align*}
    \left| |L| \sum_{k=1}^{K^\Gamma} \omega^\Gamma_k \: (v_h(p^\Gamma_k)-v_I(p^\Gamma_k)) \mu_h(p^\Gamma_k) \right|
    & \leq C' \: h_2^{1/2} \: h_2^{-1/2} \| \mu_h\|_{-\frac{1}{2},L} \: h_2^{s} \: |v_h |_{1+s,T} \\
    &\leq \dfrac{C''}{1-2s}  \: h_2^{s} \:  \| \mu_h\|_{-\frac{1}{2},L} \: |v_h |_{1,T} .
\end{align*}
By summing up all the contributions, and by taking $s = \frac{1}{2} + \frac{1}{\log \: h_2}$, we obtain the following estimate for the local error $E_L^b(\mu_h,v_h)$
\begin{align*}
    |E_L^b(\mu_h,v_h)| 
    &\leq \dfrac{\Tilde{C}}{1-2s}  h_2^s \: \| \mu_h\|_{-\frac{1}{2},L} \: |v_h |_{1,T} 
    \leq \Tilde{C}' \: h_2^{1/2}\: |\log \: h_2|  \: \| \mu_h\|_{-\frac{1}{2},L} \: \|v_h \|_{1,T} .
\end{align*}
To conclude, we sum over all the elements $L$ in $\TriaGamma$, thus obtaining the global estimate.
On the other hand, if we adopt the approximation strategy \ref{tech:Interp}, then
\[
E_L^b(\mu_h,v_h) = \langle \mu_h,v_h - \Pi_L(v_h)\rangle_{L}.
\]
Since $\TriaGamma$ is defined as the collection of boundary elements of $\TriaOmegaDue$, and both spaces $Z_h$ and $Q_h$ are linear, then $\Pi_L(v_h) = \Pi_T(v_h)$ on $L$. This means that the error with strategy \ref{tech:Interp} is exactly term (i) seen previously for this case. Therefore, using the same arguments, we can obtain also for this approximation strategy the same bound for $E^b(\mu_h,v_h)$ for both $d=2$ and $d=3$.\\
\end{proof}

\begin{remark}
    The approximation technique \ref{tech:InexQuad} cannot be straightforwardly extended to the three-dimensional case, since the bound in the $L^\infty$-norm used in this proof is no longer applicable. Indeed, according to \cite[Th.~4.4.4]{brenner2007mathematical}, the regularity of the functional space $1+s$ and the spatial dimension $d$ must satisfy the condition
    \[
    1 + s > \frac{d}{2} .
    \]
    Therefore, since $v_h \in H^{1+s}(\Omega)$ only for $0 \leq s < 1/2$, it becomes clear how this condition is satisfied only for $d=2$, but not for $d=3$.
\end{remark}

\noindent
We can now state the convergence estimate for \Cref{pb:A-BLM/FD_inex}.

\begin{theorem}
\label{th:conv_inex}
    Suppose that the same hypotheses of \Cref{th:ExUn_inex} hold, with the exception of \Cref{ass:quad_err}. Assume that $V_h$, $Z_h$ and $Q_h$ are continuous piecewise linear finite element spaces and $\{ (p_k, \omega_k)\}^K_{k=1}$ and $\{ (p^\Gamma_k, \omega^\Gamma_k)\}^{K_\Gamma}_{k=1}$ are quadrature rules on $\TriaOmegaDue$ and $\TriaGamma$, respectively, with non-negative weights and exact for quadratic polynomials. If $(u,z,\lambda)$ is the solution of \Cref{pb:A-BLM/FD} and $(u_h^\star,z_h^\star,\lambda_h^\star)$ the solution of \Cref{pb:A-BLM/FD_inex}, considering either the approximation technique \ref{tech:InexQuad} or \ref{tech:Interp} for $d=2$ or technique \ref{tech:Interp} for $d=3$, then the following convergence estimate holds true for some $C > 0$ independent of $h$
\begin{align*}
    \|u - u_h^\star\|_V \leq C & \Big\{ \inf\limits_{v_h \in V_h} \|u -v_h \|_V + \inf\limits_{\mu_h \in Q_h} \|\lambda - \mu_h \|_Q + \inf \limits_{s_h \in Z_h} \| z-s_h\|_Z \\
     & + h_2^{3/2} \: |\log \: h_2| \left( |u|_{2,\Omega} + \| \lambda \|_Q \right)
    \Big\}.
\end{align*}

\end{theorem}

\begin{proof}

By leveraging the theory of \GspPb{}  \cite[Th.2.2]{GenSaddlePointPb}, we obtain
\begin{align*}
    \|u-u_h^\star \|_V 
    \leq C(1 &+\Tilde{\alpha}^{-1}) \Bigg\{ (1 + \Tilde{\gamma}) \Bigg[ (1 + (\Tilde{\beta}_2)^{-1}) \inf
    _{v_h \in V_h} \left( \|u-v_h \|_V  + \sup_{\mu_h \in Q_h}\dfrac{(\bb{2} - \Tb{2})(v_h,\mu_h)}{\|\mu_h \|_Q} \right) \\
    &+ \inf_{v_h \in V_h} \|u-v_h \|_V \Bigg] 
     + \inf_{\mu_h \in Q_h} \left[ \|\lambda - \mu_h \|_Q + \sup_{v_h \in V_h} \dfrac{(c - \Tilde{c})\left(v_h,\psi_h(\mu_h)\right)}{\|v_h \|_V} \right] \Bigg\},
\end{align*}
where $\Tilde{c}(\cdot,\cdot)$ and $\Tb{2}(\cdot,\cdot)$ refer to the bilinear forms resulting from either approximation strategy \ref{tech:InexQuad} or \ref{tech:Interp}.
We bound the first infimum selecting $u_h \in V_h$, solution of \Cref{pb:A-BLM/FD_discr}
\begin{align*}
    \|u-u_h^\star \|_V 
    \leq C(1 &+\Tilde{\alpha}^{-1}) \Bigg\{ (1 + \Tilde{\gamma}) \Bigg[ (1 + (\Tilde{\beta}_2)^{-1}) \left( \|u- u_h \|_V  + \sup_{\mu_h \in Q_h}\dfrac{(\bb{2} - \Tb{2})(u_h,\mu_h)}{\|\mu_h \|_Q} \right) \\
    &+ \inf_{v_h \in V_h} \|u-v_h \|_V \Bigg] 
     + \inf_{\mu_h \in Q_h} \left[ \|\lambda - \mu_h \|_Q + \sup_{v_h \in V_h} \dfrac{(c - \Tilde{c})\left(v_h,\psi_h(\mu_h)\right)}{\|v_h \|_V} \right]  \Bigg\}.
\end{align*}
Now we want to exploit the results of \Cref{th:quad_err}, in particular the element-wise bound obtained in the proof. Following the strategy proposed in \cite{boffi_quadrature_error}, we notice that
\begin{align*}
(\bb{2} - \Tb{2})(u_h,\mu_h) &= (\bb{2} - \Tb{2})(u_h - \Pi^1(u),\mu_h) \\
&\leq C h_2^{1/2} \: |\log \: h_2| \sum_{L \in \TriaGamma} \: \| \mu_h\|_{-\frac{1}{2},L} \: \|u_h - \Pi^1(u) \|_{1,T} \\
&\leq C h_2^{1/2} \: |\log \: h_2| \sum_{L \in \TriaGamma} \: \| \mu_h\|_{-\frac{1}{2},L} \: \left(\|u_h - u \|_{1,T} + \|u - \Pi^1(u) \|_{1,T} \right)\\
&\leq C h_2^{1/2} \: |\log \: h_2| \: \|\mu_h\|_Q \: \left(\|u_h - u \|_V + h_2 \:|u|_{2,\Omega} \right),
\end{align*}
where $\Pi^1(u) \in Z_h$ is the piece-wise linear interpolant of $u$ on $\Omega_2$, and $T \in \TriaOmegaDue$ is the element having $L \in \TriaGamma$ as external boundary.\\
Concerning the other infimum, we first observe that, by the continuity of $\psi_h$
and the triangle inequality,
\[
\|\psi_h(\mu_h)\|_{0,\Omega_2} \leq \|\psi_h(\mu_h)\|_{1,\Omega_2}
\leq \|\mu_h\|_{Q}
\leq \|\lambda\|_{Q} + \|\lambda - \mu_h\|_{Q}.
\]
Combining this
estimate with \Cref{th:quad_err} yields
\begin{align*}
\inf_{\mu_h \in Q_h} &\left[ \|\lambda - \mu_h \|_Q + \sup_{v_h \in V_h}
\dfrac{(c - \Tilde{c})\left(v_h,\psi_h(\mu_h)\right)}{\|v_h \|_V} \right] \\
&\leq
\inf_{\mu_h \in Q_h} \left[ \|\lambda - \mu_h \|_Q
+ C \, h_2^{3/2} \, |\log h_2| \, \|\psi_h(\mu_h)\|_{0,\Omega_2} \right] \\
&\leq
\inf_{\mu_h \in Q_h} \left[ \|\lambda - \mu_h \|_Q
+ C \, h_2^{3/2} \, |\log h_2| \, \big( \|\lambda\|_{Q} + \|\lambda - \mu_h\|_{Q} \big) \right] \\
&=
\big(1 + C \, h_2^{3/2} \, |\log h_2| \big) \inf_{\mu_h \in Q_h} \|\lambda - \mu_h \|_Q
+ C \, h_2^{3/2} \, |\log h_2| \, \|\lambda\|_{Q}.
\end{align*}

\noindent
Collecting the results and considering that, for \Cref{lm:kernel2_inex}, $h_2$ must be smaller than a constant, we obtain
\begin{align*}
    \|u-u_h^\star \|_V 
    \leq \Tilde{C} \Bigg\{ &\inf_{v_h \in V_h} \|u-v_h \|_V  + \inf_{\mu_h \in Q_h} \|\lambda - \mu_h \|_Q + \|u- u_h \|_V + h_2^{3/2}\: |\log \: h_2 | \: \left(|u|_{2,\Omega} + \| \lambda\|_{Q} \right)\Bigg\}.
\end{align*}

\noindent
Finally, leveraging the convergence estimate for $u_h$ reported in \Cref{th:conv_exact}, we obtain the desired estimate.\\
\end{proof}

\subsection{Numerical test for inf-sup condition}
\label{sec:infsup_test}
Up to this point, the \textit{inf-sup} condition related to $a(\cdot,\cdot)$, i.e. \cref{itm:1bis}, was kept as an additional assumption. In this section, we present a numerical test to investigate its validity. Specifically, we aim to investigate whether the constant $\tilde{\alpha}$ does not vanish as $h$ tends to zero, remaining instead bounded from below.
To achieve this task, we follow the strategy presented in \cite[Sec. 5.3]{regaz}, where, through some projections operators, the action of $a(\cdot,\cdot)$ was restricted to the kernels $\Khh{i}$ for $i=1,2$, and the computation of the \textit{inf-sup} constant was recast as an algebraic problem.

In what follows, we denote by $n_V$ and $n_Q$ the dimensions of the spaces $V_h$ and $Q_h$, respectively. The proposed numerical test is very general and can be applied to any \GspPb{}, provided that the following quantities are well defined and computable.

\begin{itemize}
    \item The matrices $A\in \mathbb{R}^{n_V\times n_V}$, $B_1\in \mathbb{R}^{n_Q\times n_V}$ and $B_2\in \mathbb{R}^{n_Q\times n_V}$ associated with the bilinear form $a(\cdot ,\cdot)$, $\Tbh{1}(\cdot ,\cdot)$ and $\Tb{2}(\cdot ,\cdot)$, respectively, such that
    \begin{align*}
        &a(u_h,v_h) = \textbf{v}^\top A \textbf{u} \quad \forall \, u_h,v_h \in V_h, \\
        &\Tbh{1}(u_h,\mu_h) = \bm{\mu}^\top B_1 \textbf{u} \quad \forall \, (u_h,\mu_h) \in V_h \times Q_h, \\
        &\Tb{2}(u_h,\mu_h) = \bm{\mu}^\top B_2 \textbf{u} \quad \forall \,    (u_h,\mu_h) \in V_h \times Q_h,
    \end{align*}
    where we denote by bold letters the vectors collecting the degrees of freedom associated with the corresponding functions.
    
    \item The matrix $N_h\in \mathbb{R}^{n_V\times n_V}$ that allows to link the $V$-norm of $u_h \in V_h$ with its algebraic counterpart $\textbf{u} \in \mathbb{R}^{n_V} $, i.e.
    \begin{align*}
    \| u_h \|_V = \| N_h \textbf{u} \|_2 \quad \forall \, u_h \in V_h,
    \end{align*}
    where $\| \cdot \|_2$ denotes the euclidean norm.
\end{itemize}
Thanks to these matrices, we can rewrite \cref{itm:1bis} as
\begin{align*}
\inf\limits_{u_h \in \Khh{2}} \:
\sup\limits_{v_h \in \Khh{1}}
\dfrac{a(u_h,v_h)}{\|v_h \|_V \|u_h\|_V} =
\inf_{\hat{\textbf{u}} \in \mathbb{R}^{n_V - n_Q}} \: \sup\limits_{\hat{\textbf{v}} \in \mathbb{R}^{n_V - n_Q}} \dfrac{\hat{\textbf{v}}^\top \hat{A} \hat{\textbf{u}} }{\|\hat{\textbf{v}} \|_2 \|\hat{\textbf{u}}\|_2} 
= \sigma_{\mathrm{min}}(\hat{A}),
\end{align*}
where $\hat{A} = (\Psi_h^1)^\top N_h^{-\top} A_h N_h^{-1} \Psi_h^2$ , $\Psi_h^i$ is obtained by collecting an orthonormal basis of 
$\operatorname{Kern}(B_i N_h^{-1})$ and $\sigma_{\mathrm{min}}(\hat{A})$ is the lowest singular value of $\hat{A}$
(for more details see \cite[Sec. 5.3]{regaz}).
In conclusion, verifying \cref{itm:1bis} consists in checking that the lowest singular value of $\hat{A}$ remains bounded away from zero as $h \to 0$, that is to say there exists a constant $\tilde{\alpha} > 0 $ such that $\sigma_{\mathrm{min}}(\hat{A}) \geq \tilde{\alpha}$ for any $h > 0$.

\begin{figure}
    \centering
    \includegraphics[width=0.8\linewidth]{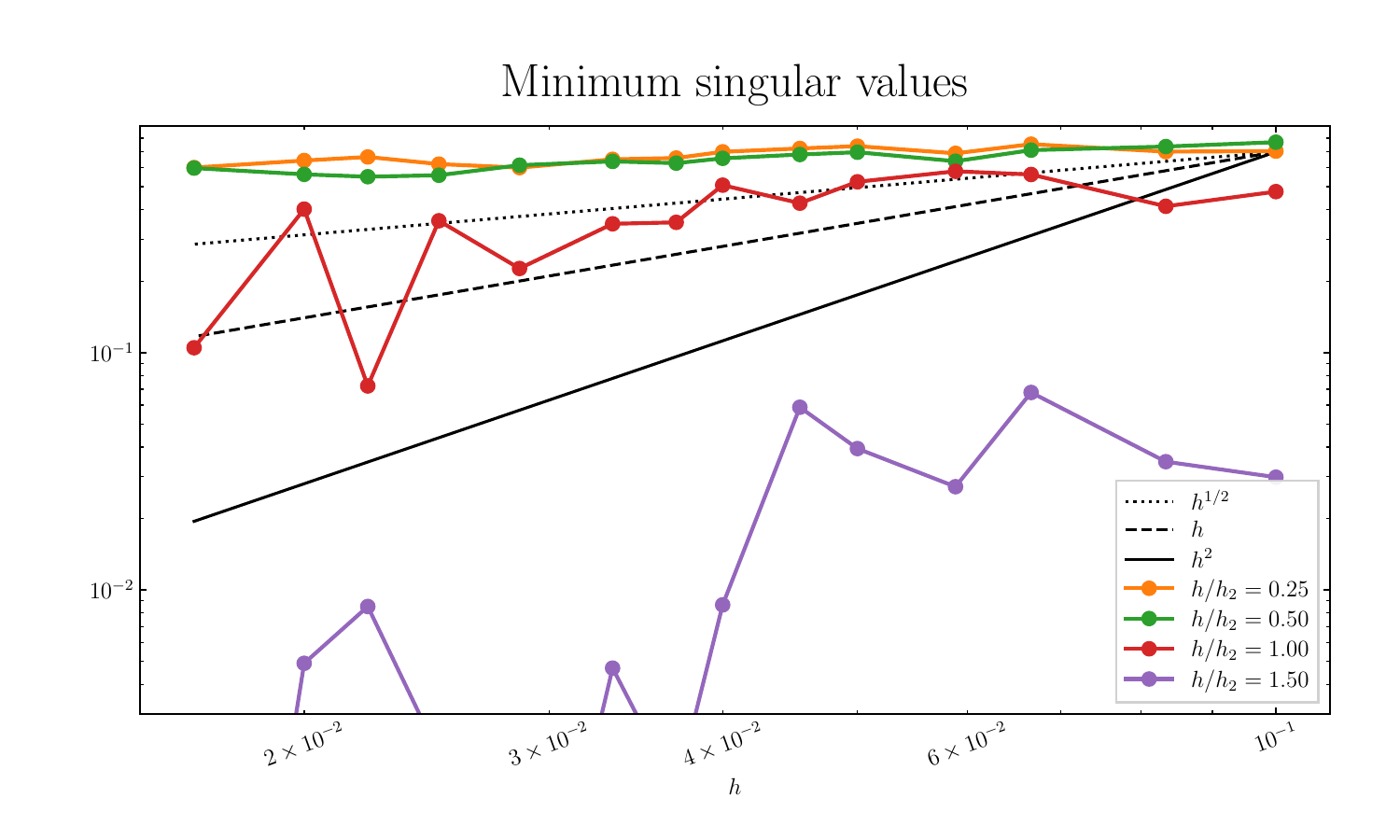}
    \caption{Plot of the minimum singular values of e $\hat{A}$ for different levels of refinement.}
    \label{fig:min_singVal}
\end{figure}

To investigate this condition numerically, we considered meshes with different refinement levels, while keeping the ratio $h/h_2$ constant.
More specifically, we considered a two-dimensional problem and we tested values of $h/h_2$ in $\{1.5, 1, 0.5, 0.25\}$ to assess how the stability of the method depends on this parameter.
For each configuration, we computed the values of $\sigma_{min}(\hat{A})$ and plotted their trends with respect to $h$.
As we can notice from \Cref{fig:min_singVal}, for small values of $h/h_2$, corresponding to a background mesh $\TriaOmega$ finer than $\TriaOmegaDue$, the minimum singular values remain essentially constant and bounded away from zero.
In contrast, for large $h/h_2$, the minimum singular value exhibits a decreasing trend, indicating the possible onset of numerical instabilities.
These results suggest that \cref{itm:1bis} is satisfied provided that the ratio $h/h_2$ is sufficiently small.
Notably, this condition matches one of the hypotheses already required by \Cref{th:ExUn_inex}.

%% file: chapters_A_FD/results.tex
\section{Numerical results}
\label{sec:num_res}
In this section, we present some numerical results for both two- and three-dimensional cases. The objective is threefold: to gain insight into the mechanisms by which the proposed methods extend the solution inside the domain $\Omega_2$; to numerically validate the theoretical results and assess the global order of convergence of the discrete solution; and to compare the proposed method with other immersed methods in terms of the trade-off between accuracy and computational effort.

\subsection{2D test cases}
\begin{figure}
    \centering
    \begin{tikzpicture}
    \node[anchor=south west,inner sep=0] (img) at (0,0) {\includegraphics[width=0.9\linewidth]{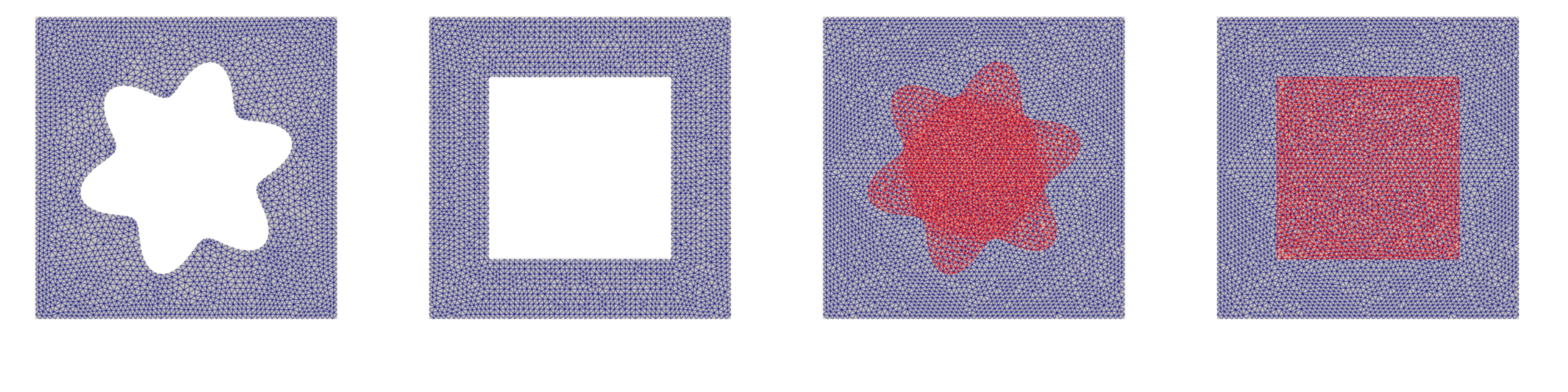}};
    \begin{scope}[x={(img.south east)},y={(img.north west)}]
        \node at (0.12,0.07) {(a)};
    \end{scope}
    \begin{scope}[x={(img.south east)},y={(img.north west)}]
        \node at (0.37,0.07) {(b)};
    \end{scope}
    \begin{scope}[x={(img.south east)},y={(img.north west)}]
        \node at (0.62,0.07) {(c)};
    \end{scope}
    \begin{scope}[x={(img.south east)},y={(img.north west)}]
        \node at (0.87,0.07) {(d)};
    \end{scope}
\end{tikzpicture}

    \caption{Geometric configuration for the two-dimensional test cases. We show both the conforming triangulations of the domain $\Omega_1$ ((a) and (b)) and the overlapping triangulations for domains $\Omega$ and $\Omega_2$ ((c) and (d)).}
    \label{fig:2d_meshes}
\end{figure}

\begin{figure}
    \centering
\includegraphics[width=1.0\linewidth]{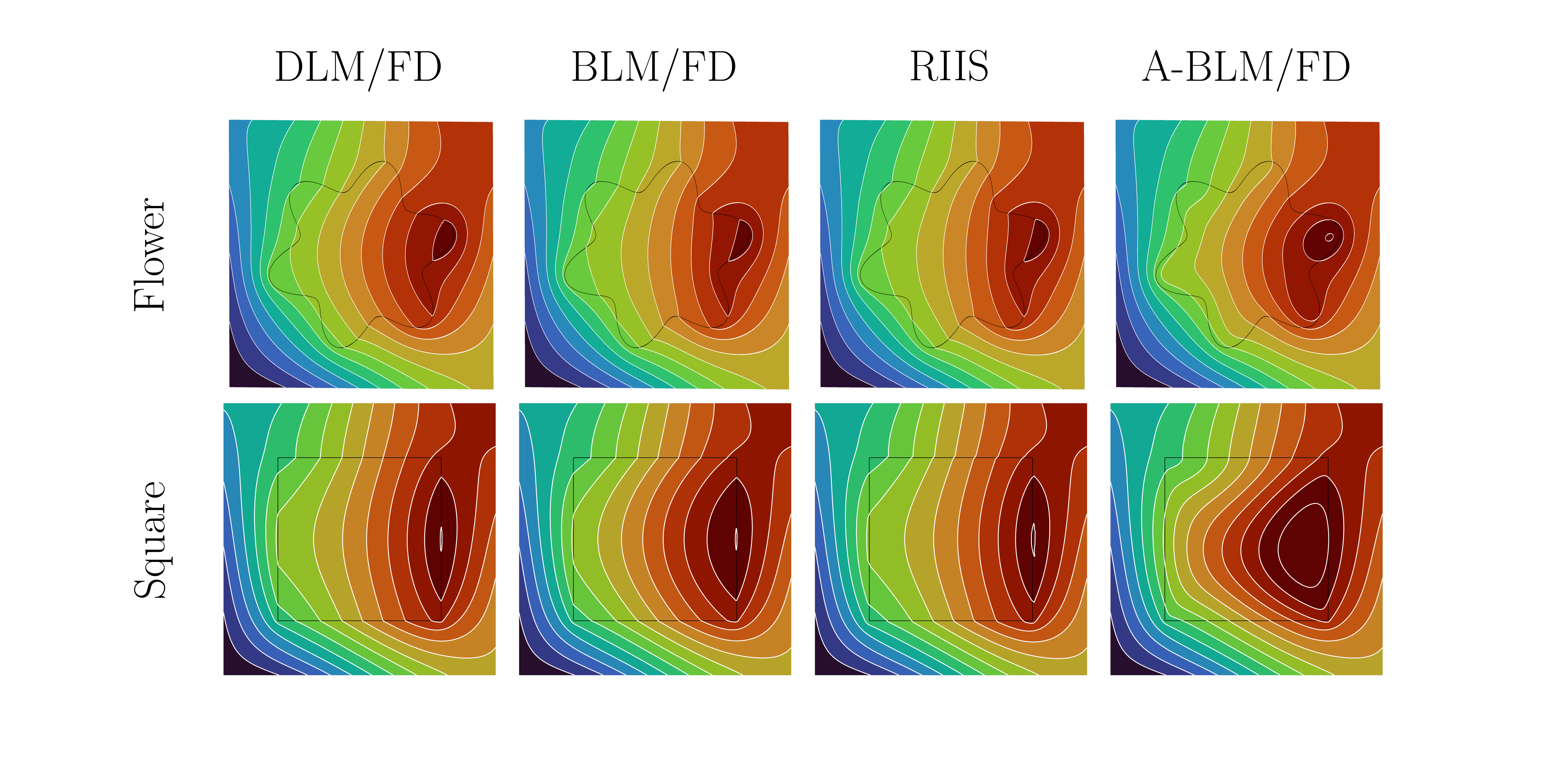}
    \caption{Numerical solutions of the two-dimensional test case using different numerical methods and different geometries. For these simulations, we kept the ratio $h/h_2$ constant and equal to 0.5.}
    \label{fig:2d_solutions}
\end{figure}

For the two-dimensional case, we consider $\Omega = [-0.5 , 0.5]^2 $, forcing term $f = 1$ in $\Omega$, interface datum $g = \sin(\pi x) + \cos(\pi y) $ on $\Gamma$ and we impose Dirichlet condition $g_D = \sin(\pi x) + \tanh(y)$ on $\partial \Omega$.
As immersed inclusions, we consider a flower-shaped domain, which satisfies the regularity condition of \Cref{th:equivalence_P1-P2}, and the square $[-0.3 , 0.3]^2$, which only belongs to the class of Lipschitz domains (\Cref{fig:2d_meshes}). We approximate the solution of the Poisson problem for both domains, by the \ac{DLM/FD}, \ac{BLM/FD}, \ac{RIIS}, and \ac{A-BLM/FD} methods. 
We developed our numerical solvers using FreeFem++ \cite{FreeFem}, a C++ finite element software package for solving partial differential equations for non-linear multi-physics systems. For the coupling terms, we adopted approximation strategy \ref{tech:InexQuad}, introduced in \Cref{sec:quad_err}. The results are reported in \Cref{fig:2d_solutions}.

\begin{figure}
    \centering
    \includegraphics[width=1\linewidth]{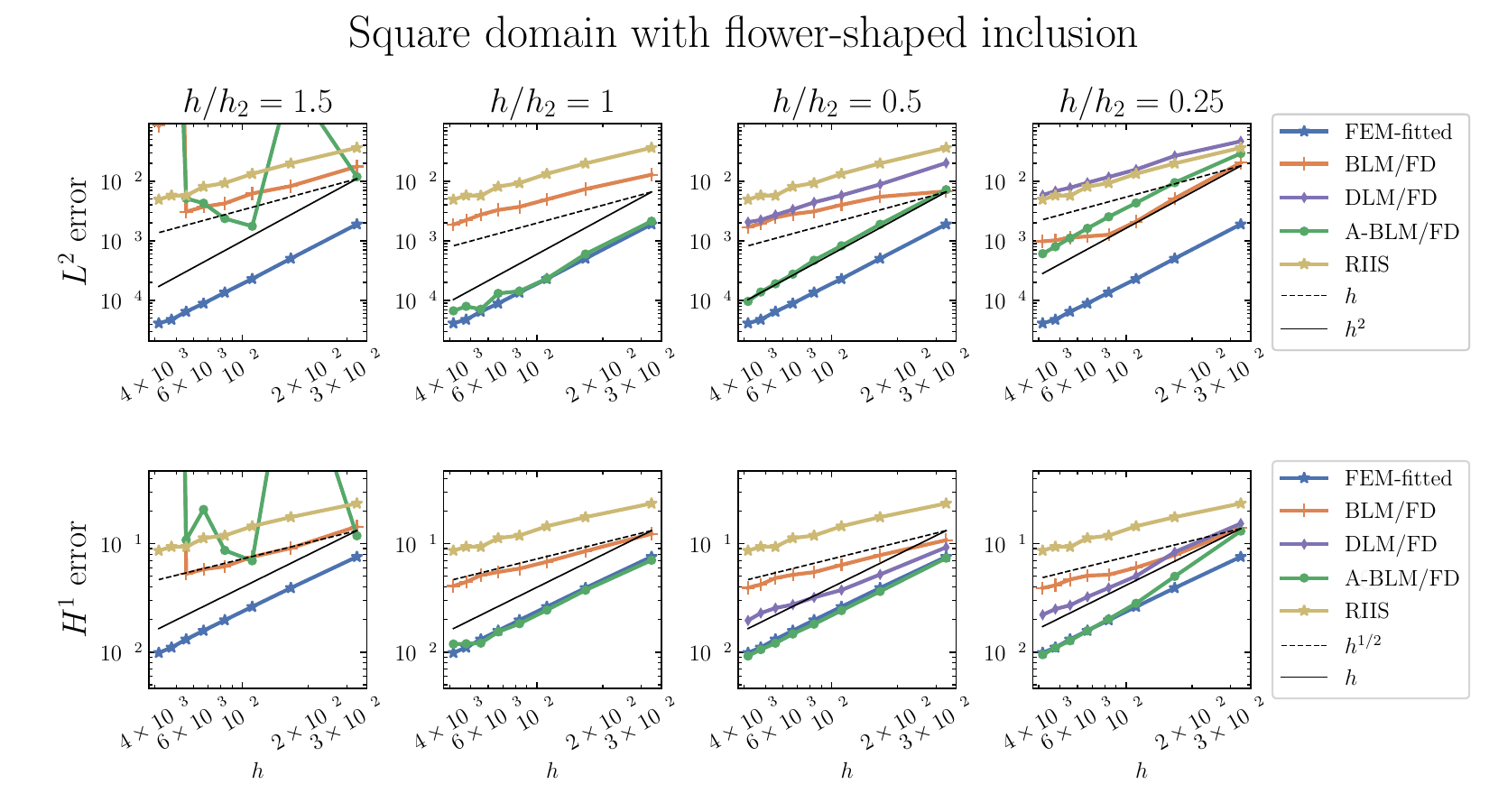}
    \caption{Convergence test for the flower-shaped inclusion. While keeping fixed the ratio $h/h_2$, we show the $L^2$ and $H^1$ errors at different levels of refinement.}
    \label{fig:2d_conv_flower}
\end{figure}

\begin{figure}
    \centering
    \includegraphics[width=1\linewidth]{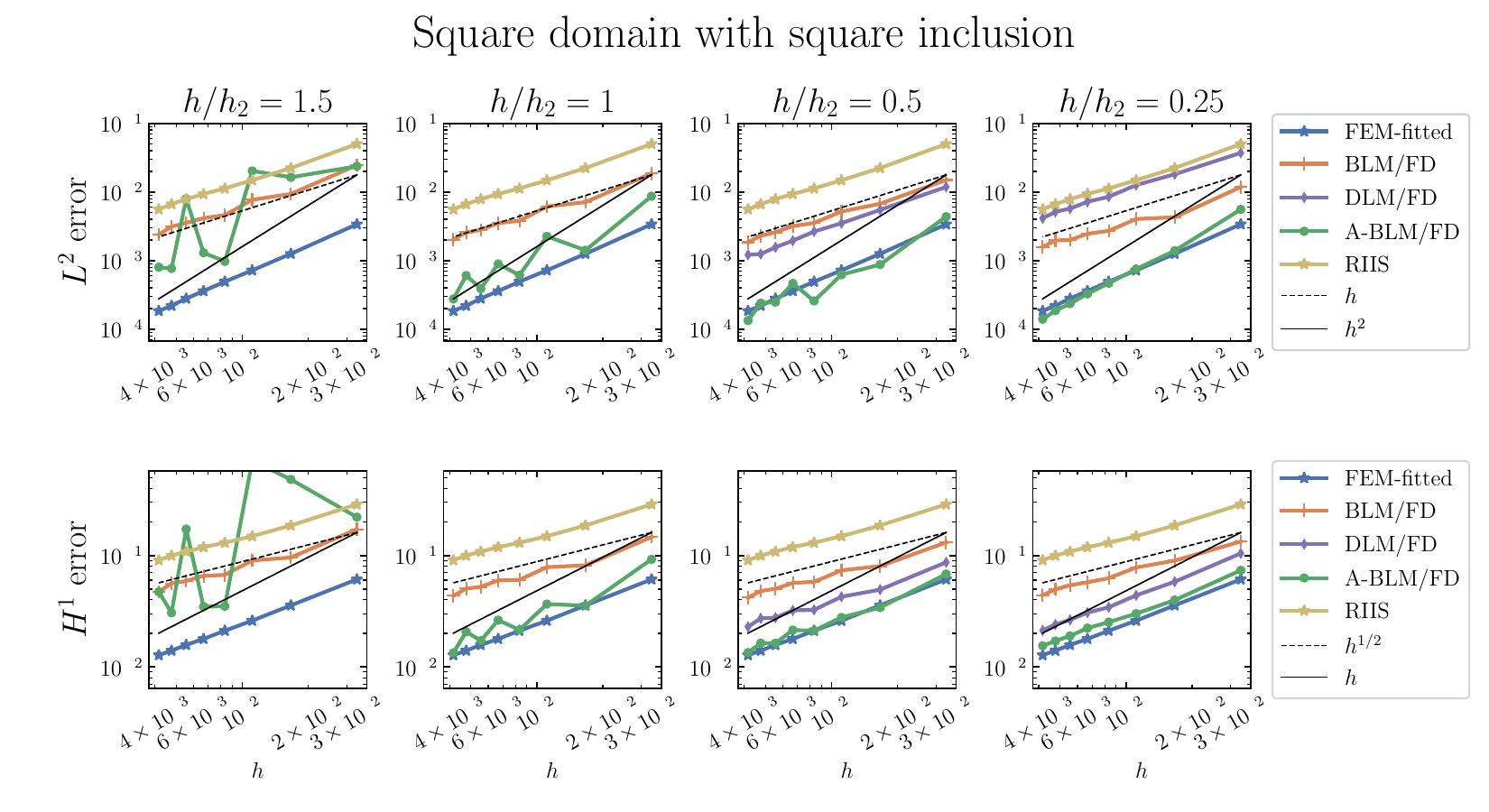}
    \caption{Convergence test for the square inclusion. While keeping fixed the ratio $h/h_2$, we show the $L^2$ and $H^1$ errors at different levels of refinement.}
    \label{fig:2d_conv_square}
\end{figure}

From a qualitative point of view, it is apparent how the \ac{A-BLM/FD} method produces a smoother solution $u_h$ with respect to the other methods, whose solutions present gradient discontinuities across the interface.
Moreover, we perform a convergence test for all the above-mentioned methods, with different choices of the ratio $h/h_2$.
We consider the $L^2$ and $H^1$-norm of the errors. 
Since the analytical solution is not available, we approximate the errors by considering a reference solution obtained through the standard \ac{FEM} method using a very fine conforming mesh (\Cref{fig:2d_meshes} (a-b)).
From the results collected in \Cref{fig:2d_conv_flower,fig:2d_conv_square}, we first observe that \ac{A-BLM/FD} converges only for sufficiently small values of $h/h_2$, consistently with theoretical findings.
Moreover, we find that, for $h/h_2$ small enough, the \ac{A-BLM/FD} method exhibits the same convergence behavior as the standard \ac{FEM} approach on fitted meshes, confirming the theoretical convergence results and that the use of inexact integration does not adversely affect the global convergence rate.
In particular, for the flower-shaped domain, \ac{A-BLM/FD} achieves the optimal convergence rate.
On the other hand, for the square case, the convergence order of \ac{A-BLM/FD} still coincides with the standard \ac{FEM} one, although it is suboptimal. 
This loss of optimality can be attributed to the reentrant corners of the physical domain $\Omega_1$, which may prevent the solution from attaining full $H^2(\Omega_1)$ regularity \cite[Sec.8.6]{salsa}.


\begin{figure}
    \centering
    \includegraphics[width=1\linewidth]{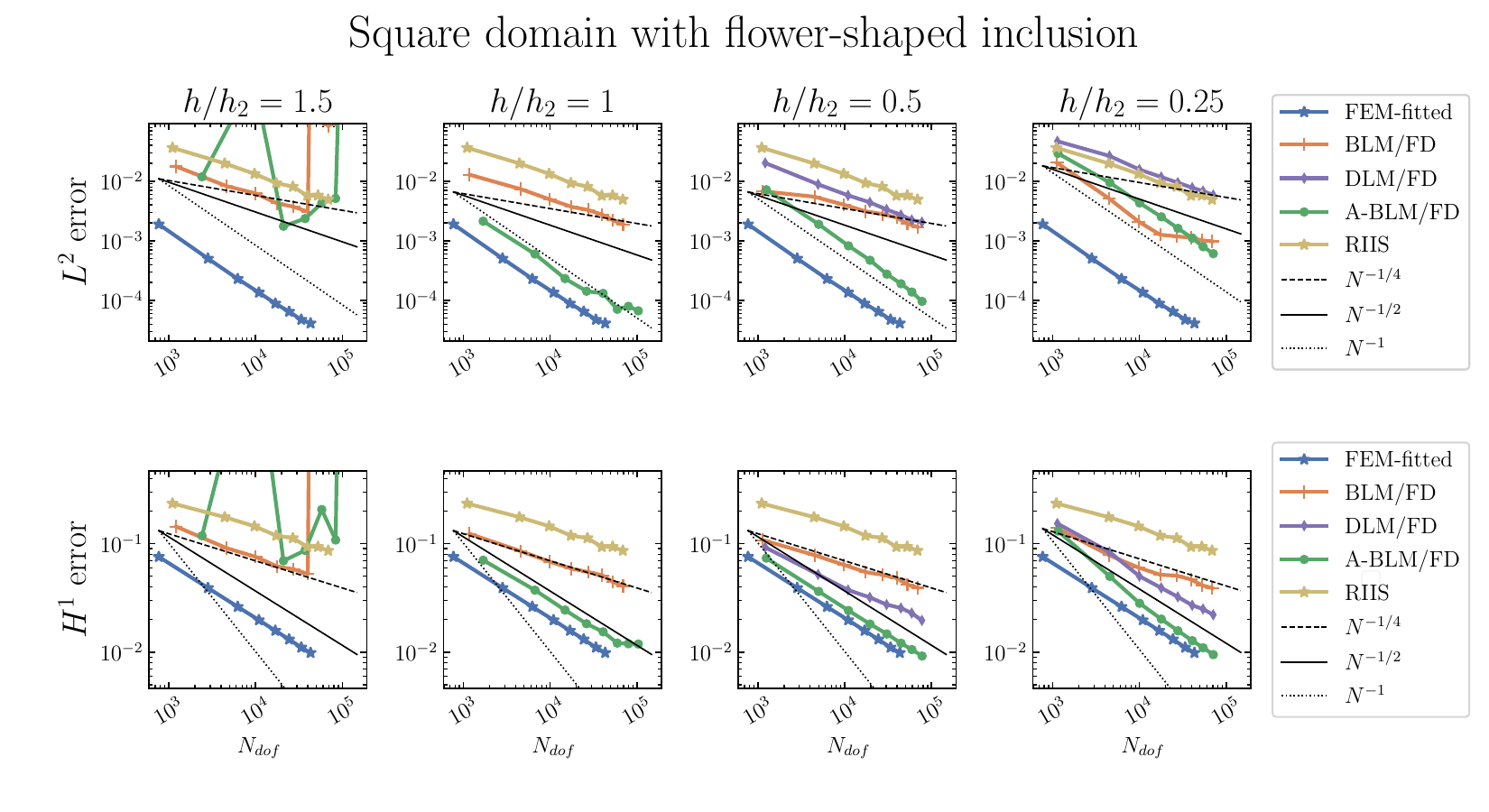}
    \caption{Convergence test for the flower-shaped inclusion with respect to the total number of degrees of freedom.}
    \label{fig:2d_conv_dof_flower}
\end{figure}

\begin{figure}
    \centering
    \includegraphics[width=1\linewidth]{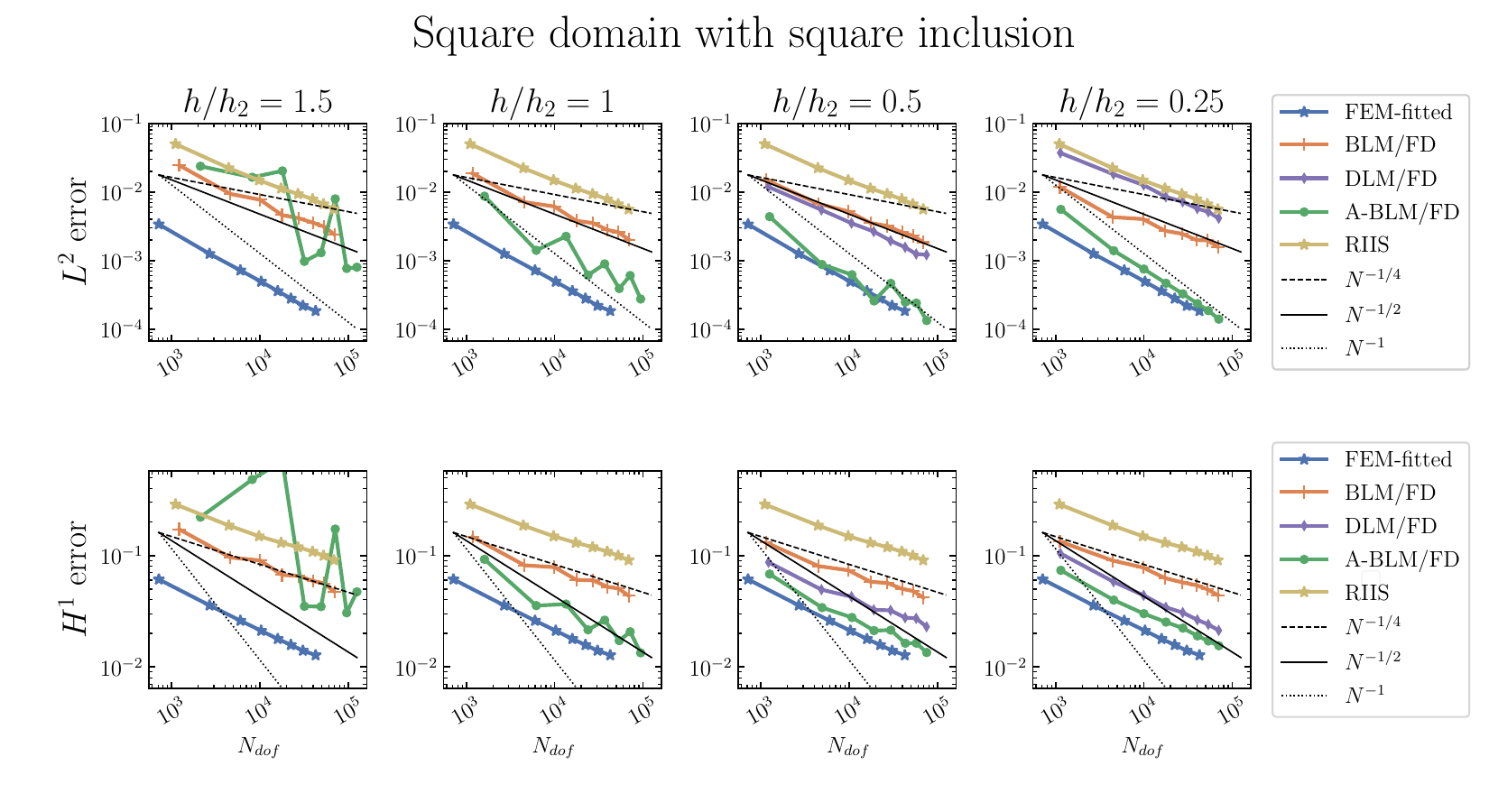}
    \caption{Convergence test for the square inclusion with respect to the total number of degrees of freedom.}
    \label{fig:2d_conv_dof_square}
\end{figure}

The same conclusion can be drawn from \Cref{fig:2d_conv_dof_flower,fig:2d_conv_dof_square}, where the error norms are measured against the total number of degrees of freedom ($N_{dof}$). The results show that, for a given total number of DoFs, the \ac{A-BLM/FD} method achieves higher accuracy with respect to the other unfitted methods considered.


\begin{figure}
  \centering
  \includegraphics[width=1\textwidth]{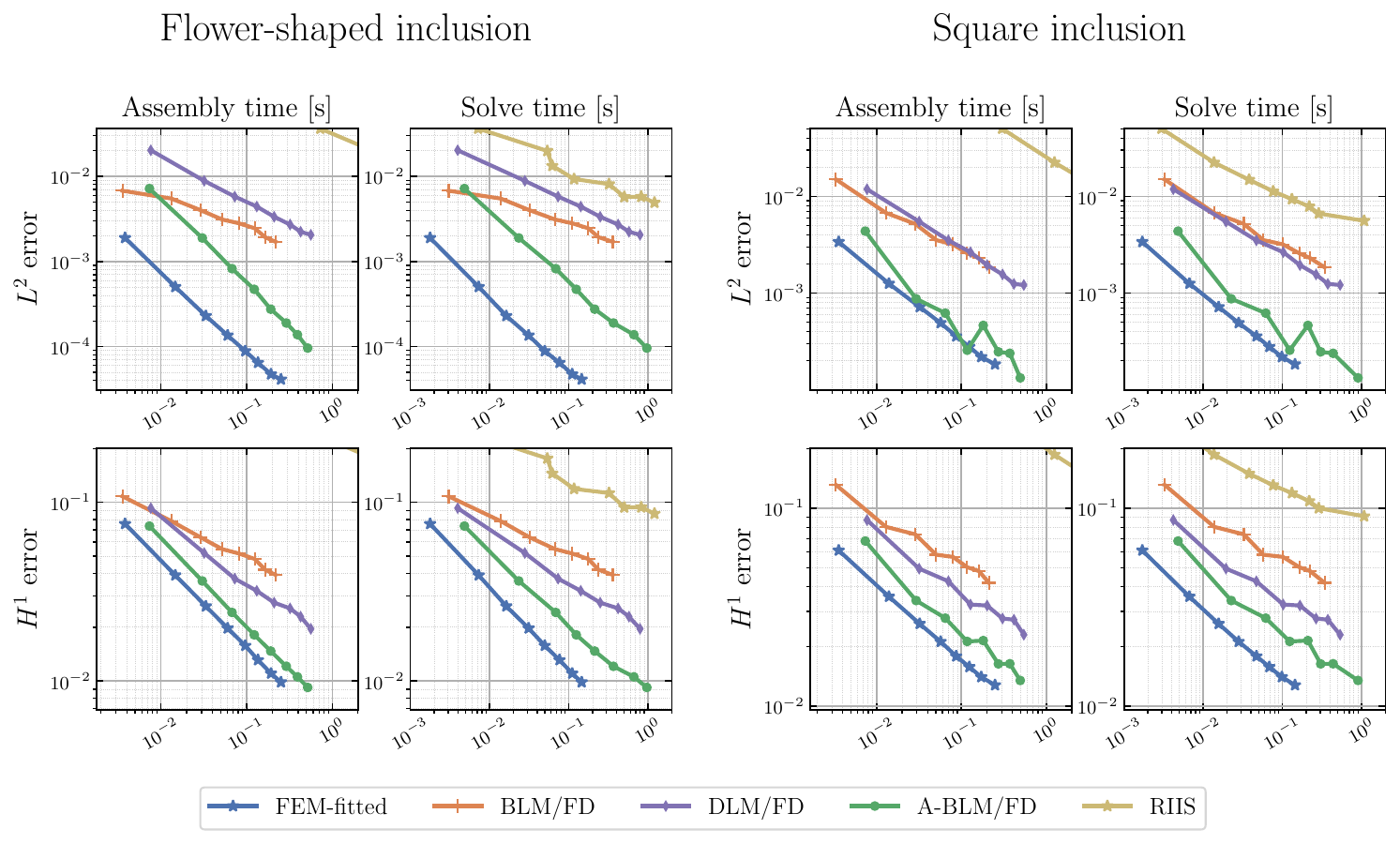}
  \caption{Assembly and solve time measured against the $L^2$ and $H^1$-norm of the errors. The plot on the left refers to the flower-shaped inclusion, while the one on the right refers to the square inclusion. In both cases, we increase the level of refinement, keeping the ratio  $h/h_2$ constant and equal to $0.5$.} 
  \label{fig:2d_ErrVsTime}
\end{figure}

To conclude our numerical investigation, we measure the time spent in assembling and solving the linear system associated to each method. For solving the systems, we rely on the sparse direct solver UMFPACK \cite{UMFPACK}, using just one process on the departmental cluster\footnote{The cluster features nodes fitted with two AMD EPYC 7413 24-core processors, which collectively provide 96 threads per node. The nodes are equipped with 512 GB of RAM each.}.
The results are reported in \Cref{fig:2d_ErrVsTime}.
Compared with the other unfitted methods, the \ac{A-BLM/FD} approach proves to be competitive also from a computational standpoint, as it attains higher accuracy within the same computational time.

\subsection{3D test cases}
For the three-dimensional case, we consider $\Omega = [-0.55 , 0.45]^3$ with a spherical inclusion of radius $R = 0.3$ centred in the origin. The forcing term is taken as $f = \sin(\pi x) \sin(\pi y) \sin(\pi z)$ in $\Omega$, the interface datum as $g = 1$ on $\Gamma$ and we impose Dirichlet boundary condition $g_D = 0$ on $\partial\Omega$. 
In this test case, we limit our study to \ac{DLM/FD}, \ac{BLM/FD} and \ac{A-BLM/FD} methods and we compute the errors with respect to a reference solution obtained numerically through a \ac{FEM} simulation on a finer fitted mesh.
The numerical solvers used in this test case were implemented inside \(\text{life}^{\textcolor{red}{x}}\) \cite{lifex,lifex_buc}, a high-performance Finite Element library based on deal.ii \cite{dealii} developed for cardiac applications. The methods were implemented adopting the approximation strategy \ref{tech:Interp}, leveraging tools developed inside deal.ii library \cite{dealii,particles} that support parallel distributed meshes.

\begin{figure}
  \begin{minipage}{0.48\textwidth}
    \centering
    \includegraphics[width=0.9\textwidth]{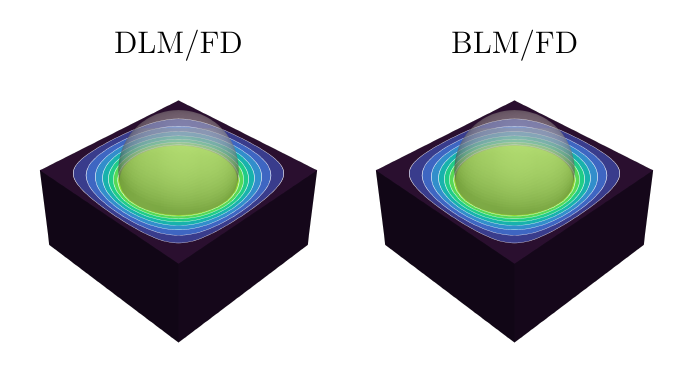}
    \includegraphics[width=0.45\textwidth]{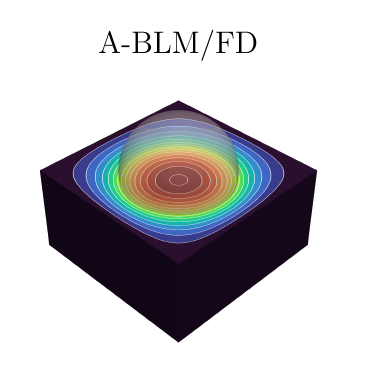}
    \label{fig:3d_results_a}
  \end{minipage}
  \begin{minipage}{0.48\textwidth}
    \centering
    \includegraphics[width=0.9\textwidth]{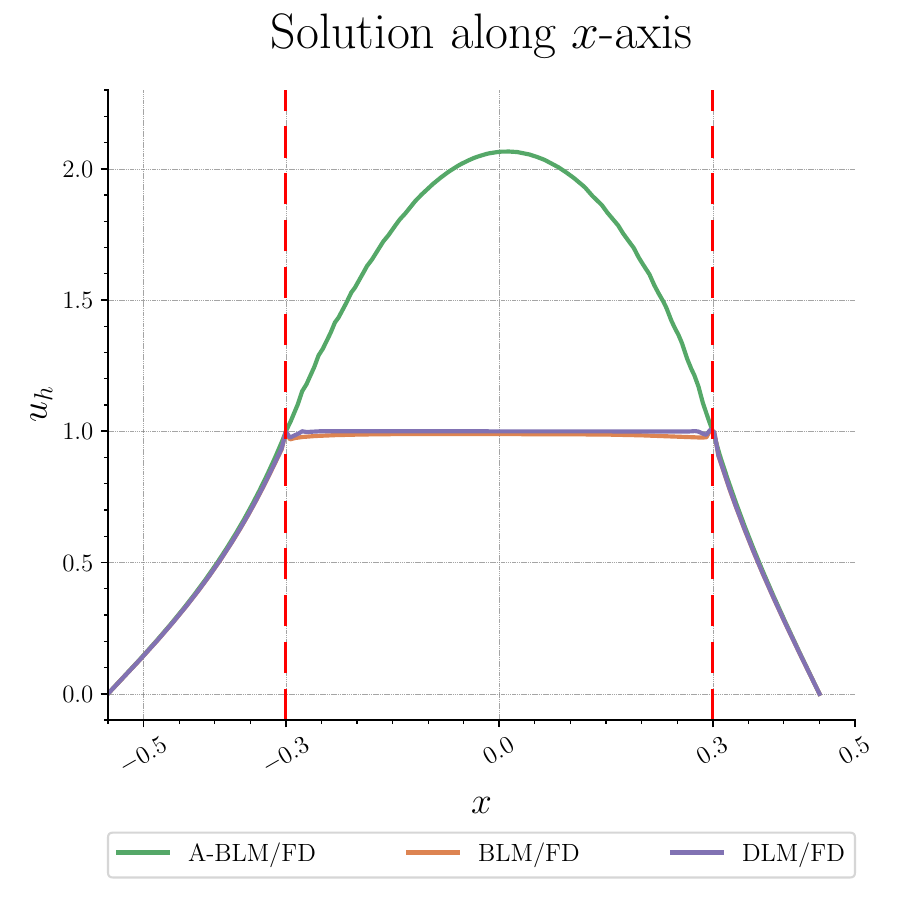}
    \label{fig:3d_results_b}
  \end{minipage}  
  \caption{(left) Numerical solutions of the three-dimensional test case with \ac{DLM/FD}, \ac{BLM/FD} and \ac{A-BLM/FD}. For these simulations, we keep the ratio $h/h_2$ fixed at $0.5$.
  (right) Behavior of the solutions $u_h$ along the $x$-axis. The two dashed red lines mark the location of the interface.} 
  \label{fig:3d_results}
\end{figure}

From \Cref{fig:3d_results}, it can be qualitatively observed how the different methods extend the solution inside the sphere.
As for the previous test case, the solution $u_h$ provided by the \ac{A-BLM/FD} exhibits no visible gradient discontinuities across the interface and extends the solution smoothly, while the standard fictitious domain approaches extend the solution almost constantly inside the fictitious region (see \Cref{fig:3d_results} (right)).

\begin{figure}
    \centering
    \includegraphics[width=0.8\linewidth]{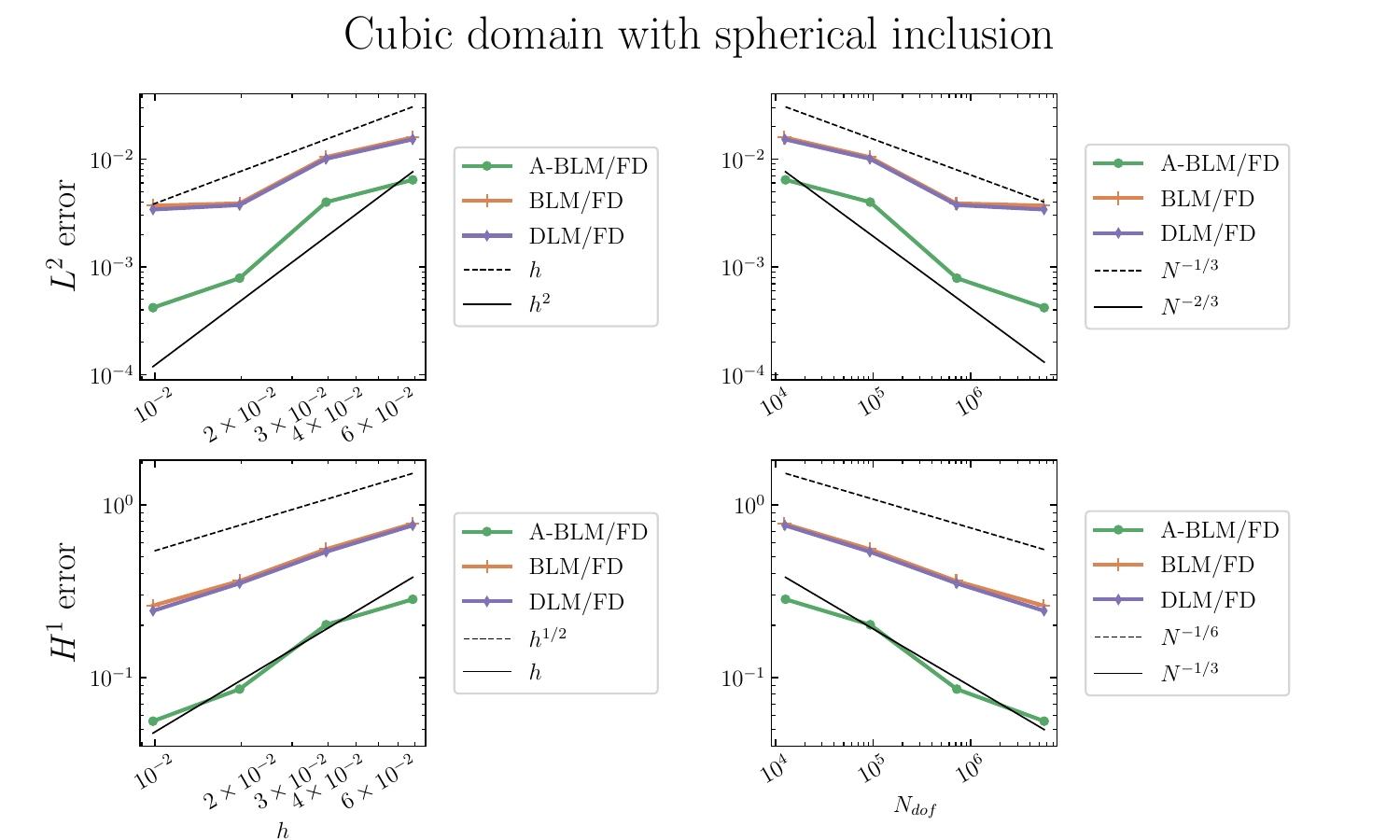}
    \caption{Convergence test for the three-dimensional case. While keeping fixed the ratio $h/h_2$, we show the $L^2$ and $H^1$ errors at different levels of refinement (left) and total number of degrees of freedom (right).}
    \label{fig:3d_conv_sphere}
\end{figure}

From the convergence study reported in \Cref{fig:3d_conv_sphere}, we observe that the optimal order of convergence in the $H^1$-norm is attained only by \ac{A-BLM/FD}, thereby confirming the theoretical findings, also for the three-dimensional case.
Although the $L^2$-error of \ac{A-BLM/FD} does not clearly exhibit the optimal convergence rate, it nevertheless shows that the \ac{A-BLM/FD} method achieves a higher level of accuracy than the standard FD methods.

%% file: chapters_A_FD/conclusion.tex
\section{Conclusions}
\label{sec:conclusions}
We have developed a novel unfitted method for elliptic problems defined on domains with embedded inclusions. The proposed formulation enhances the standard fictitious domain method by extending the solution in a smoother way inside the fictitious region.
This improved extension mechanism plays a key role in the convergence properties of the method. 
In particular, under suitable regularity assumptions, the method achieves optimal convergence rates in situations where standard fictitious domain approaches may suffer from reduced accuracy due to a less regular extension across the interface. 
This behavior has been consistently observed in the numerical experiments presented in both two- and three-dimensional settings.

We have analyzed the continuous formulation, establishing its equivalence to the original problem and the uniqueness of the physical solution. We have also studied the discrete formulation within the framework of \GspPb{s}, proving its well-posedness under suitable assumptions.
For the evaluation of the coupling terms, we considered two different inexact integration strategies to avoid computationally expensive sub-partitioning of the meshes, at the cost of an additional quadrature error.
For both inexact integration strategies, we derived analytical estimates for the resulting quadrature errors, showing that, for linear finite elements, these strategies do not affect the overall convergence rate in the $H^1$-norm.